\pdfoutput=1
\documentclass[11pt,reqno]{amsart}
\usepackage[margin=1.15in]{geometry} 

\usepackage[utf8]{inputenc}
\usepackage[T1]{fontenc}
\usepackage{lmodern}
\usepackage{microtype}
\usepackage{amssymb}
\usepackage{graphicx}
\usepackage[percent]{overpic}
\usepackage[caption=false,font=footnotesize,labelfont=rm,textfont=rm]{subfig}
\usepackage{booktabs}
\usepackage[below]{placeins}
\usepackage{xcolor}
\usepackage[colorlinks=true,linkcolor=blue!60!black,citecolor=green!45!black,urlcolor=blue!60!black]{hyperref}

\makeatletter
\@ifundefined{subjclassname@2020}{%
  \@namedef{subjclassname@2020}{\textup{2020} Mathematics Subject Classification}%
}{}
\def\section{\@startsection{section}{1}%
  \z@{.7\linespacing\@plus\linespacing}{.5\linespacing}%
  {\normalfont\bfseries\centering}}
\def\@secnumfont{\bfseries}
\makeatother

\numberwithin{equation}{section}

\theoremstyle{plain}
\newtheorem{theorem}{Theorem}[section]
\newtheorem{lemma}[theorem]{Lemma}
\newtheorem{corollary}[theorem]{Corollary}

\theoremstyle{definition}
\newtheorem{definition}[theorem]{Definition}

\theoremstyle{remark}
\newtheorem{remark}[theorem]{Remark}

\DeclareMathOperator{\diam}{diam}
\DeclareMathOperator{\meas}{meas}

\newcommand{\R}{\mathbb{R}}
\newcommand{\PP}{\mathbb{P}}
\newcommand{\T}{\mathcal{T}}
\newcommand{\V}{V_{h,p}}
\newcommand{\Om}{\Omega}
\newcommand{\norm}[1]{\left\|#1\right\|}
\newcommand{\enorm}[1]{\left|#1\right|_2}
\newcommand{\Anorm}[1]{\left\lvert\!\left\lvert\!\left\lvert#1\right\rvert\!\right\rvert\!\right\rvert}
\newcommand{\half}{\frac{1}{2}}
\newcommand{\jump}[1]{[\![#1]\!]}

\newcommand{\numericalplotwidth}{0.43\textwidth}

\begin{document}

\title[Patch stabilization for CutFEM with large polynomial degrees]{Patch stabilization for cut finite element method\\ with large polynomial degrees}

\author[B. Li]{Buyang Li}
\address{Department of Applied Mathematics, The Hong Kong Polytechnic University, Hung Hom, Kowloon, Hong Kong}
\email{buyang.li@polyu.edu.hk}

\author[G. Lin]{Guotao Lin}
\address{The Hong Kong Polytechnic University Shenzhen Research Institute, Shenzhen 518057, China}
\email{guotao.lin@polyu.edu.hk}


\begin{abstract}
Unfitted finite element methods simplify mesh generation by allowing computational meshes to be independent of physical boundaries. Although ghost-penalty stabilization yields condition-number bounds independent of the cut position, the resulting condition numbers can still grow exponentially with the polynomial degree~$p$, limiting high-order accuracy and solver efficiency. We propose and analyze a degree-scaled patch-projection stabilization that eliminates this exponential growth while retaining the full continuous active finite element space, without cell aggregation or degree-of-freedom elimination. For symmetric Nitsche discretizations of the Dirichlet Poisson problem on simplicial meshes, we establish cut-independent stability, $hp$-error estimates, and $O(p^4h_{\min}^{-2})$ $L^2$ operator conditioning. To control the unpreconditioned stiffness matrix, we construct a conforming Lagrange basis for every degree~$p$ by maximizing determinants in edge, face, and interior bubble spaces. In this basis, the Euclidean stiffness-matrix condition number grows only polynomially with~$p$, uniformly in the cut configuration. Two- and three-dimensional numerical experiments confirm substantially slower condition-number growth at high degrees while maintaining high accuracy.
\end{abstract}

\maketitle

\section{Introduction}\label{sec:introduction}

Unfitted finite element methods discretize partial differential equations on background meshes that need not conform to physical boundaries or interfaces, simplifying mesh generation for complex or moving geometries. Representative formulations include unfitted Nitsche methods \cite{HansboHansbo2002}, the finite cell method \cite{DusterEtAl2008}, and cut finite element methods (CutFEM) \cite{BurmanEtAl2015}. When the boundary intersects a background element in an arbitrarily small volume fraction, however, the restricted basis functions can have tiny support and become nearly linearly dependent, producing severely ill-conditioned linear systems \cite{dePrenterEtAl2017,dePrenterEtAl2023Review}.

Ghost-penalty stabilization remedies this small-cut instability by coupling cut elements to neighboring interior elements so as to control discrete norms over the entire active mesh \cite{Burman2010,BurmanEtAl2015,GurkanMassing2019}. Standard realizations penalize either normal-derivative jumps across active interior facets or polynomial-projection residuals on local element patches \cite[Sections~4.4.1--4.4.2]{dePrenterEtAl2023Review}. On quasi-uniform meshes of size~$h$, suitable ghost penalties bound the stiffness-matrix condition number by $C(p)h^{-2}$ independently of the cut position.

Even when independent of the cut position, however, the factor $C(p)$ can grow faster than exponentially with the polynomial degree~$p$. Sticko and Kreiss \cite{StickoKreiss2019} derived ghost-penalty mass-matrix bounds with super-exponential constants in~$p$ and observed rapid growth numerically. For stiffness matrices, Gonzalez, Guo, and Yang \cite{GonzalezGuoYang2025} likewise reported super-exponential condition-number growth for a ghost-penalty unfitted spectral element method. At high degrees, such ill-conditioning impedes iterative solvers and amplifies roundoff errors in finite-precision arithmetic.

Several remedies modify the discrete space or the algebraic system. Cell aggregation constrains small-cut degrees of freedom through interior cells \cite{BadiaVerdugoMartin2018}, discrete extensions construct stable unfitted spaces \cite{BurmanHansboLarson2022}, and tailored preconditioners target the linear systems directly \cite{dePrenterEtAl2017,GrossReusken2023}. For high-order aggregated continuous elements, Badia, Neiva, and Verdugo \cite{BadiaNeivaVerdugo2022HighOrder} obtained $p$-polynomial conditioning with modal bases under the assumption that the mass-matrix condition number grows at most linearly with~$p$. Badia, Droniou, and Yemm \cite{BadiaDroniouYemm2022} established cut-independent polynomial bounds for condensed hybrid high-order systems on aggregated cut meshes using $L^2$-orthonormal face bases.

Alternative strategies rely on macro-element cell merging or inward patch projections. Chen, Li, and Xiang \cite{ChenLiXiang2021} combined interface cell merging with $hp$ domain inverse estimates for unfitted local discontinuous Galerkin methods. For smooth interfaces, Chen and Liu \cite{ChenLiu2023} developed automatic macro-element merging and locally $L^2$-orthogonal interface bases, obtaining stiffness-matrix condition numbers polynomial in~$p$ up to logarithmic factors under the interface-deviation bound $\eta_K\le 1/[p(p+1)]$. They extended the automatic merging construction to piecewise-smooth interfaces in \cite{ChenLiu2024PartII}, using hierarchical functions and orthogonalized triangular face functions. Recently, Burman, Hansbo, Larson, and Larsson \cite{BurmanHansboLarsonLarsson2026} analyzed an $H^1$ patch-projection penalty on $O(h)$ inward patches for Nitsche CutFEM. Their one-sided analysis yields $p$-explicit normal-flux control and $hp$-error bounds, without bounding active-mesh norms or matrix condition numbers.

In this paper, we analyze a degree-scaled patch-projection stabilization on the standard continuous active space~$\V$ that yields cut-independent, $p$-polynomial condition-number bounds. Each cut element~$K$ is stabilized over an overlapping patch whose core has interior-to-exterior thickness ratio $\rho\ge c_*p^2$, using the $H^1$-projection residual penalty \cite[Section~4.4.2]{dePrenterEtAl2023Review}. Rescaling the interior core segment reduces polynomial continuation across the cut element to an exterior interval of relative length $O(p^{-2})$. Because univariate polynomials of degree~$p$ grow only by an $O(1)$ factor over an $O(p^{-2})$ exterior extension, this scaling yields $p$-uniform extension bounds across the entire active mesh.

We carry out the analysis for the Dirichlet Poisson problem on bounded $C^{1,1}$ domains in $\R^d$ ($d=2,3$), using shape-regular simplicial meshes that are locally quasi-uniform near the boundary and possibly coarser in the interior. Containment of the degree-scaled patches within a fixed tubular neighborhood of radius $r_\Gamma$ around the boundary is ensured by $(1+\rho)h_\Gamma\le c_{\mathrm{geo}}r_\Gamma$, where $h_\Gamma$ is the boundary mesh size. Under this condition, we prove coercivity and $hp$-error bounds in the energy and $L^2$ norms at the effective scale $H=\max\{h,\rho h_\Gamma\}$; in particular, $\rho h_\Gamma\lesssim h$ suffices to recover the global mesh scale~$h$. We also derive an $L^2$ sensitivity estimate for perturbed linear systems and establish the basis-independent operator bound
\[
  \kappa_{L^2}(A_h)\lesssim \frac{p^4}{h_{\min}^2},
\]
where $h_{\min}$ is the minimum active element diameter.

To bound the unpreconditioned stiffness matrix~$A$ in a concrete conforming basis, we construct face-compatible nodal sets for every $p\ge1$ by maximizing Vandermonde determinants in the bubble spaces of edges, faces, and element interiors. For classical tetrahedral Fekete points, it remains open for general~$p$ whether the boundary nodes match across shared faces; optimizing face and interior bubbles separately guarantees $C^0$ conformity. Combining reference nodal stability estimates with a sharp $H^1$--$L^\infty$ simplex inverse inequality yields, on quasi-uniform meshes,
\[
  \kappa_2(A)\lesssim \frac{p^{d(d+1)}(1+\log p)}{h^2},
  \qquad d=2,3,
\]
with implied constant independent of $h$, $p$, and the cut position. Two- and three-dimensional experiments compare the method with high-order derivative-jump ghost-penalty stabilization on uniform and boundary-refined meshes. At high degrees, the proposed method yields much smaller condition numbers, and in two dimensions it attains smaller errors and requires fewer preconditioned conjugate gradient iterations.

The rest of the paper is organized as follows. Section~\ref{sec:model-notation} introduces the model problem, mesh assumptions, and notation, and Section~\ref{sec:method} defines the degree-scaled patches and CutFEM discretization. Section~\ref{sec:stability-error} proves the extension, stability, and $hp$-error estimates. Sections~\ref{sec:L2-conditioning} and~\ref{sec:ell2-conditioning} establish the $L^2$ operator and $\ell^2$ matrix conditioning bounds. Section~\ref{sec:numerics} presents numerical experiments, Section~\ref{sec:conclusions} summarizes the conclusions, and Appendices~\ref{app:reference-estimates}--\ref{app:box-approximation} collect auxiliary polynomial estimates.

\section{Model problem and notation}\label{sec:model-notation}

\subsection{Model problem and geometry}

Let $\Om\subset\R^d$ ($d=2,3$) be a bounded domain with $C^{1,1}$ boundary $\Gamma=\partial\Om$ and Lipschitz outward unit normal~$\boldsymbol{n}$. Given $f\in L^2(\Om)$ and $g\in H^{3/2}(\Gamma)$, we consider the Dirichlet Poisson problem
\begin{equation}\label{eq:poisson}
-\Delta u=f\quad\text{in }\Om,
\qquad
u=g\quad\text{on }\Gamma.
\end{equation}
Fix a sufficiently small tubular radius $r_\Gamma>0$, depending only on~$\Gamma$, and set $\Om_\Gamma:=\{\boldsymbol{x}\in\R^d:\operatorname{dist}(\boldsymbol{x},\Gamma)<r_\Gamma\}$. Because the compact $C^{1,1}$ boundary has positive reach, the nearest-point projection $\pi_\Gamma:\Om_\Gamma\to\Gamma$ is uniquely defined and Lipschitz continuous on $\Om_\Gamma$ \cite[Section~2.5]{Lytchak2024}. Consequently, the normal-coordinate map $(\boldsymbol{y},t)\mapsto\boldsymbol{y}+t\boldsymbol{n}(\boldsymbol{y})$ is bi-Lipschitz from $\Gamma\times(-r_\Gamma,r_\Gamma)$ onto $\Om_\Gamma$, with inverse given by $\pi_\Gamma$ and the signed distance to~$\Gamma$. In particular, $\pi_\Gamma(\boldsymbol{y}+t\boldsymbol{n}(\boldsymbol{y}))=\boldsymbol{y}$ for $|t|<r_\Gamma$.

\subsection{Meshes and finite element spaces}\label{sec:meshes}

Let $\Om_0$ be a fixed box containing $\overline\Om$, and let $\widetilde\T_h$ be a conforming, shape-regular background mesh of closed affine simplices on~$\Om_0$. Define the active, interior, and cut meshes by
\begin{align*}
\T_h&:=\{T\in\widetilde\T_h:T\cap\Om\ne\emptyset\},\\
\T_h^i&:=\{T\in\T_h:T\subset\Om\},
\qquad
\T_h^\Gamma:=\{T\in\T_h:T\cap\Gamma\ne\emptyset\}.
\end{align*}
Writing $h_T:=\diam(T)$, we define the global, minimum, and boundary mesh sizes
\[
h:=\max_{T\in\T_h}h_T,\qquad
h_{\min}:=\min_{T\in\T_h}h_T,\qquad
h_\Gamma:=\max_{T\in\T_h^\Gamma}h_T.
\]
Let $\T_h^b\subset\T_h$ be a boundary refinement submesh containing $\T_h^\Gamma$ such that
\begin{equation}\label{eq:boundary-mesh}
\max_{T\in\T_h^b}h_T\lesssim h_\Gamma\lesssim\min_{T\in\T_h}h_T,
\end{equation}
with constants independent of mesh sizes, $p$, and the cut position; globally quasi-uniform meshes satisfy~\eqref{eq:boundary-mesh} with $\T_h^b=\T_h$.

Let $\Om_h:=\operatorname{int}\bigl(\bigcup_{T\in\T_h}T\bigr)$ denote the active domain. For an integer $p\ge1$, let $\PP_p(T)$ denote polynomials of total degree at most~$p$ on~$T$, and define the continuous finite element space
\[
\V:=\{\,v_h\in C^0(\overline{\Om_h}):v_h|_T\in\PP_p(T)\ \forall T\in\T_h\,\}\subset H^1(\Om_h).
\]
Equivalently, $\V$ is the restriction to $\overline{\Om_h}$ of the continuous piecewise-$\PP_p$ space on~$\widetilde\T_h$.

We denote the Euclidean vector norm by $\enorm{\cdot}$, the induced spectral matrix norm by $\norm{\cdot}_2$, the $d$-dimensional Lebesgue measure of $E$ by $\meas_d(E)$ (or $|E|$), and the cardinality of a finite set~$S$ by $\#S$. We write $a\lesssim b$ when $a\le Cb$ for a constant $C>0$, and $a\simeq b$ when $a\lesssim b\lesssim a$. Unless stated otherwise, implied constants depend only on $\Om$, $\Om_0$, $d$, the mesh-regularity and comparison constants in~\eqref{eq:boundary-mesh}, and the fixed parameters $c_*$, $c_{\mathrm{geo}}$, $\gamma_s$, and $\gamma_D$ introduced below. They are always independent of $h$, $h_\Gamma$, $h_{\min}$, $p$, $\rho$, and the cut position.

\section{CutFEM formulation}\label{sec:method}

\subsection{Patch construction}\label{sec:patch-construction}

\begin{figure}[!htbp]
\centering
{\begin{overpic}[width=0.46\linewidth]{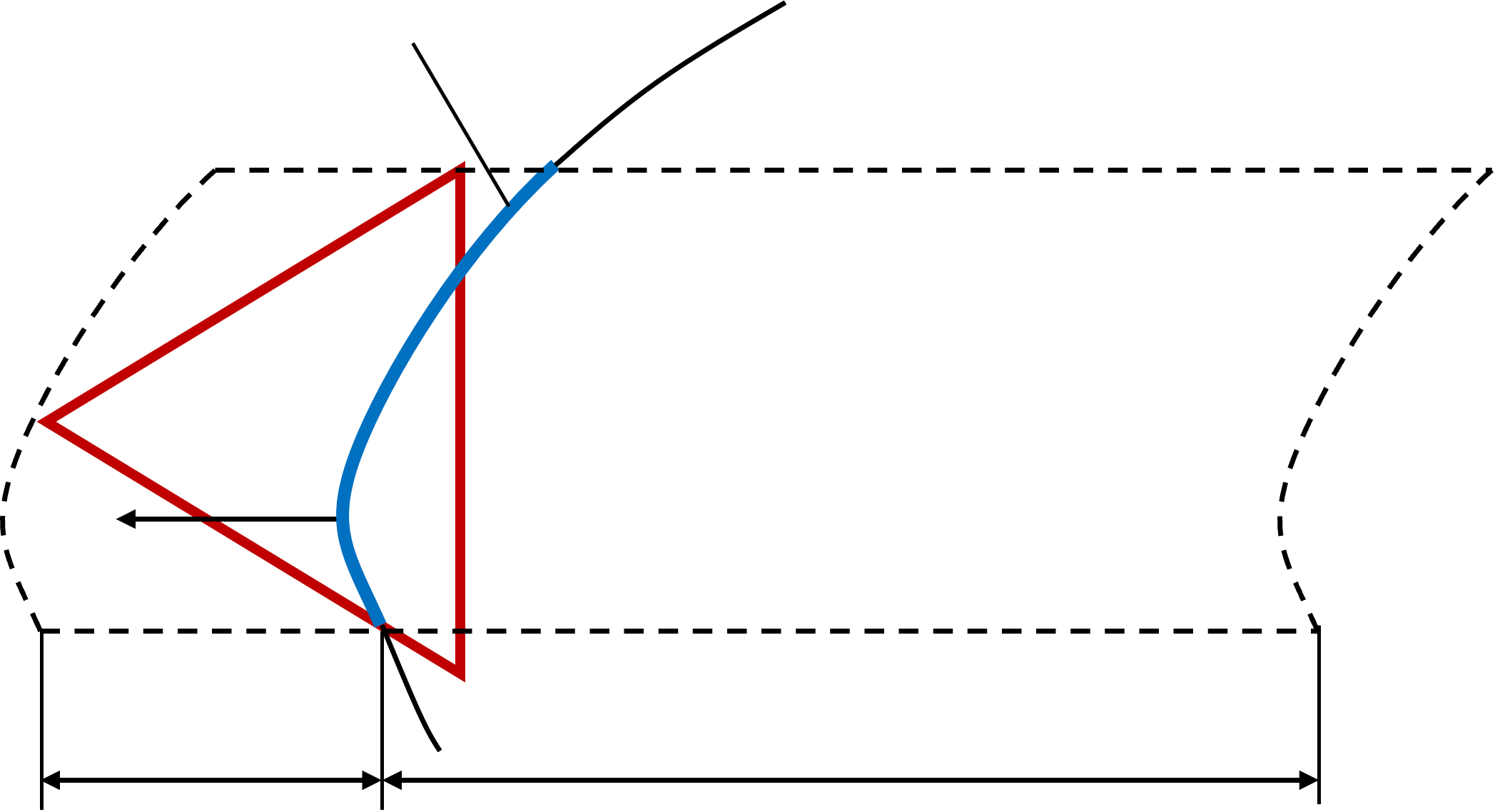}
\put(16,29){\makebox(0,0){$K$}}
\put(56.5,50){\makebox(0,0){$\Gamma$}}
\put(27.5,56){\makebox(0,0){$B_K$}}
\put(15,23.5){\makebox(0,0){$\boldsymbol d_K$}}
\put(96,28.5){\makebox(0,0){$\Om$}}
\put(62,28.5){\makebox(0,0){$\omega_K^{\mathrm{core}}$}}
\put(14.5,5.8){\makebox(0,0){$h_K^{\mathrm{out}}$}}
\put(57,5.8){\makebox(0,0){$\rho h_K^{\mathrm{out}}$}}
\end{overpic}}
\caption{Construction of $\omega_K^{\mathrm{core}}$ from the boundary base $B_K$ along $\boldsymbol d_K$, with exterior and interior thicknesses $h_K^{\mathrm{out}}$ and $\rho h_K^{\mathrm{out}}$.}
\label{fig:core-construction}
\end{figure}

For each cut element $K\in\T_h^\Gamma$, set $K_{\mathrm{out}}:=K\setminus\Om$, choose an anchor point $\boldsymbol{x}_{\Gamma,K}\in K\cap\Gamma$, and fix the normal direction $\boldsymbol{d}_K:=\boldsymbol{n}(\boldsymbol{x}_{\Gamma,K})$. For sufficiently small~$h_\Gamma$, $\Gamma$ is locally a uniformly Lipschitz graph in direction~$\boldsymbol{d}_K$ near~$K$, so every ray $\boldsymbol{x}-t\boldsymbol{d}_K$ ($t\ge0$) from $\boldsymbol{x}\in K_{\mathrm{out}}$ meets this graph uniquely. This defines the exterior thickness
\begin{equation}\label{eq:directional-thickness-bound}
0\le h_K^{\mathrm{out}}
:=\sup_{\boldsymbol{x}\in K_{\mathrm{out}}}
\min\{\,t\ge0:\boldsymbol{x}-t\boldsymbol{d}_K\in\Gamma\,\}
\lesssim h_\Gamma
\end{equation}
and the relatively open boundary base
\[
B_K:=\operatorname{int}_\Gamma\bigl\{\,
\boldsymbol{z}\in\Gamma:\exists\,t\in[0,h_K^{\mathrm{out}}]\text{ with }
\boldsymbol{z}+t\boldsymbol{d}_K\in K_{\mathrm{out}}
\,\bigr\},
\]
which is projected along $\boldsymbol{d}_K$ and may extend slightly beyond $K\cap\Gamma$.
Fix $c_*>0$ independently of $h$, $h_\Gamma$, $p$, $\rho$, and the cut position, and assume $\rho\ge c_*p^2$ together with the boundary resolution condition
\begin{equation}\label{eq:patch-scales}
(1+\rho)h_\Gamma\le c_{\mathrm{geo}}r_\Gamma,
\end{equation}
where $0<c_{\mathrm{geo}}\le1$ is a sufficiently small fixed constant ensuring that all patches remain inside~$\Om_\Gamma$ within uniform local boundary charts. Define the patch core (Figure~\ref{fig:core-construction}) by
\begin{equation}\label{eq:core}
\omega_K^{\mathrm{core}}
:=\bigl\{\,
\boldsymbol{z}+t\boldsymbol{d}_K:
\boldsymbol{z}\in B_K,\ -\rho h_K^{\mathrm{out}}<t<h_K^{\mathrm{out}}
\,\bigr\},
\end{equation}
which extends a distance $\rho h_K^{\mathrm{out}}\lesssim\rho h_\Gamma$ into~$\Om$, and define the stabilization patch by
\[
\T_K^{\mathrm{patch}}
:=\{K\}\cup\{\,T\in\T_h:T\cap\omega_K^{\mathrm{core}}\cap\Om\ne\emptyset\,\},
\qquad
\omega_K:=\operatorname{int}\Bigl(\bigcup\nolimits_{T\in\T_K^{\mathrm{patch}}}T\Bigr).
\]
We require $\T_K^{\mathrm{patch}}\subset\T_h^b$ for all $K\in\T_h^\Gamma$, so that $h_T\simeq h_\Gamma$ for all $T\in\T_K^{\mathrm{patch}}$ by~\eqref{eq:boundary-mesh}. By the definition of $B_K$ and~\eqref{eq:directional-thickness-bound}, $\omega_K$ lies in a $\boldsymbol{d}_K$-aligned cylinder of transverse radius $O(h_\Gamma)$ and axial length $O(h_\Gamma+\rho h_K^{\mathrm{out}})$, hence $\diam(\omega_K)\lesssim h_\Gamma+\rho h_K^{\mathrm{out}}\lesssim(1+\rho)h_\Gamma$. Once $\rho$ is chosen, condition~\eqref{eq:patch-scales} can be enforced by either global or local boundary mesh refinement.

\subsection{Stabilization and discrete problem}\label{sec:patch-stabilization}\label{sec:discrete-problem}

Let $\PP_p(\omega_K)$ denote the space of restrictions of polynomials in $\PP_p(\R^d)$ to~$\omega_K$. Following the patch-projection residual framework \cite[Section~4.4.2]{dePrenterEtAl2023Review} (see also \cite{BurmanHansboLarsonLarsson2026} on $O(h)$ patches), define the local $H^1$-projection $\Pi_K^\nabla:H^1(\omega_K)\to\PP_p(\omega_K)$ by
\begin{equation}\label{eq:patch-projection}
\bigl(\nabla(\Pi_K^\nabla v-v),\nabla q\bigr)_{L^2(\omega_K)}=0\quad\forall q\in\PP_p(\omega_K),
\qquad
(\Pi_K^\nabla v-v,1)_{L^2(\omega_K)}=0.
\end{equation}
For a fixed stabilization parameter $\gamma_s>0$, set $s_h(w_h,v_h):=\sum_{K\in\T_h^\Gamma}s_h^K(w_h,v_h)$, where
\begin{equation}\label{eq:stabilization}
s_h^K(w_h,v_h)
:=\gamma_s\bigl(\nabla(w_h-\Pi_K^\nabla w_h),\nabla(v_h-\Pi_K^\nabla v_h)\bigr)_{L^2(\omega_K)}.
\end{equation}
To impose the Dirichlet data weakly, let $\{\Gamma_K\}_{K\in\T_h^\Gamma}$ be a measurable partition of~$\Gamma$ with $\Gamma_K\subseteq K\cap\Gamma$, and write $\partial_{\boldsymbol n}v_h:=\boldsymbol n\cdot\nabla(v_h|_K)$ on~$\Gamma_K$. Fix a sufficiently large Nitsche parameter $\gamma_D>0$ independently of mesh sizes, $p$, and the cut position. We then define the symmetric Nitsche form $a_h$, the stabilized form $A_h:=a_h+s_h$, and the functional $\ell_h$ on~$\V$ by
\begin{align*}
a_h(w_h,v_h)
&:=(\nabla w_h,\nabla v_h)_{L^2(\Om)}
 -\sum_{K\in\T_h^\Gamma}\Bigl(
 (\partial_{\boldsymbol{n}} w_h,v_h)_{L^2(\Gamma_K)}
 +(w_h,\partial_{\boldsymbol{n}} v_h)_{L^2(\Gamma_K)}\\
&\qquad\qquad\qquad\qquad\qquad\qquad
 -\frac{\gamma_Dp^2}{h_K}(w_h,v_h)_{L^2(\Gamma_K)}
 \Bigr),\\
\ell_h(v_h)
&:=(f,v_h)_{L^2(\Om)}
 -\sum_{K\in\T_h^\Gamma}\Bigl(
 (g,\partial_{\boldsymbol{n}} v_h)_{L^2(\Gamma_K)}
 -\frac{\gamma_Dp^2}{h_K}(g,v_h)_{L^2(\Gamma_K)}
 \Bigr).
\end{align*}
The discrete problem seeks $u_h\in\V$ such that
\begin{equation}\label{eq:discrete-problem}
A_h(u_h,v_h)=\ell_h(v_h)
\qquad\forall v_h\in\V.
\end{equation}
We equip $\V$ with the discrete energy norm
\[
\Anorm{v_h}^2
:=\norm{\nabla v_h}_{L^2(\Om)}^2+s_h(v_h,v_h)
+\sum_{K\in\T_h^\Gamma}\frac{\gamma_Dp^2}{h_K}\norm{v_h}_{L^2(\Gamma_K)}^2.
\]

\begin{remark}[Alternative $L^2$ patch stabilization]\label{rem:L2-patch}
With $\Pi_K:L^2(\omega_K)\to\PP_p(\omega_K)$ denoting the $L^2$ projection, one may instead use a degree-scaled version of the $L^2$ patch penalty in \cite[Eq.~(4.16)]{dePrenterEtAl2023Review},
\[
s_{h,L^2}^K(w_h,v_h):=\gamma_s\frac{p^4}{h_\Gamma^2}\bigl(w_h-\Pi_Kw_h,v_h-\Pi_Kv_h\bigr)_{L^2(\omega_K)}.
\]
\end{remark}

\begin{remark}[Other finite element spaces]
For continuous tensor-product $\mathbb Q_p$ elements, one may use the same patch-projection form, with suitable adjustments to the projection space or patch geometry in the core extension step below. Discontinuous Galerkin spaces additionally require interior facet-jump penalties on each patch in~\eqref{eq:stabilization} (or the $L^2$ penalty of Remark~\ref{rem:L2-patch}) to control piecewise-constant modes across element interfaces.
\end{remark}

\section{Stability and error analysis}\label{sec:stability-error}

Throughout the analysis below, the domain, mesh, and patch containment assumptions of Sections~\ref{sec:model-notation} and~\ref{sec:patch-construction} remain in force.

\subsection{Local extension estimates}

We first control polynomials on each patch core $\omega_K^{\mathrm{core}}$ by their restrictions to the physical core $\omega_K^{\mathrm{core}}\cap\Om$, and then transfer this control to finite element functions on~$K$ through the projection residual.

\begin{lemma}[Core extension estimate]\label{lem:core-extension}
Assume \eqref{eq:patch-scales} and $\rho\ge c_*p^2$. For every $K\in\T_h^\Gamma$ and $q\in\PP_p(\R^d)$,
\[
\norm{q}_{L^2(\omega_K^{\mathrm{core}})}
\lesssim\norm{q}_{L^2(\omega_K^{\mathrm{core}}\cap\Om)},
\]
with implied constant independent of $h$, $h_\Gamma$, $p$, $\rho$, and the cut position, and similarly componentwise for $\nabla q$.
\end{lemma}

\begin{proof}
Set $I_0=[-1,1]$, $I_\varepsilon=[-1,1+\varepsilon]$, and $\varepsilon=2/\rho$. The univariate domain inverse estimate \cite[Lemma~2.3]{ChenLiXiang2021} gives, for every $\chi\in\PP_p(I_\varepsilon)$,
\[
\norm{\chi}_{L^2(I_\varepsilon\setminus I_0)}^2
\le\half\Bigl[\bigl(1+\varepsilon+\sqrt{\varepsilon(2+\varepsilon)}\bigr)^{2p+1}-1\Bigr]\norm{\chi}_{L^2(I_0)}^2.
\]
Since $1+\varepsilon+\sqrt{\varepsilon(2+\varepsilon)}\le\exp(\sqrt{2\varepsilon})$ and $p^2\varepsilon\le2/c_*$, it follows that $\norm{\chi}_{L^2(I_\varepsilon)}\lesssim\norm{\chi}_{L^2(I_0)}$. For each $\boldsymbol{z}\in B_K$, $t\mapsto q(\boldsymbol{z}+t\boldsymbol{d}_K)$ lies in $\PP_p$, so affine scaling yields
\[
\int_{-\rho h_K^{\mathrm{out}}}^{h_K^{\mathrm{out}}}|q(\boldsymbol{z}+t\boldsymbol{d}_K)|^2\,\mathrm{d}t
\lesssim\int_{-\rho h_K^{\mathrm{out}}}^{0}|q(\boldsymbol{z}+t\boldsymbol{d}_K)|^2\,\mathrm{d}t.
\]
Changing variables via $\boldsymbol{x}=\boldsymbol{z}+t\boldsymbol{d}_K$ gives
\begin{align*}
\norm{q}_{L^2(\omega_K^{\mathrm{core}})}^2
&=\int_{B_K}\int_{-\rho h_K^{\mathrm{out}}}^{h_K^{\mathrm{out}}}
|q(\boldsymbol{z}+t\boldsymbol{d}_K)|^2|\boldsymbol{n}(\boldsymbol{z})\cdot\boldsymbol{d}_K|\,\mathrm{d}t\,\mathrm{d}\boldsymbol{z}\\
&\lesssim\int_{B_K}\int_{-\rho h_K^{\mathrm{out}}}^{0}
|q(\boldsymbol{z}+t\boldsymbol{d}_K)|^2|\boldsymbol{n}(\boldsymbol{z})\cdot\boldsymbol{d}_K|\,\mathrm{d}t\,\mathrm{d}\boldsymbol{z}
=\norm{q}_{L^2(\omega_K^{\mathrm{core}}\cap\Om)}^2.
\end{align*}
Applying the same argument to each component of $\nabla q$ completes the proof.
\end{proof}

\begin{lemma}[Local extension estimates]\label{lem:local-extension}
Assume \eqref{eq:patch-scales} and $\rho\ge c_*p^2$. For every $v_h\in\V$ and $K\in\T_h^\Gamma$,
\begin{align}
\norm{\nabla v_h}_{L^2(K)}^2
&\lesssim\norm{\nabla v_h}_{L^2(\omega_K\cap\Om)}^2+s_h^K(v_h,v_h),
\label{eq:local-gradient-control}\\
\norm{v_h}_{L^2(K)}^2
&\lesssim\norm{v_h}_{L^2(\omega_K\cap\Om)}^2+s_h^K(v_h,v_h).
\label{eq:local-L2-control}
\end{align}
\end{lemma}

\begin{proof}
Since $\operatorname{int}K\setminus\overline\Om\subset\omega_K^{\mathrm{core}}$ and $\omega_K^{\mathrm{core}}\cap\Om\subset\omega_K\cap\Om$, omitting null sets and applying Lemma~\ref{lem:core-extension} imply that every $q\in\PP_p(\R^d)$ satisfies
\begin{equation}\label{eq:local-polynomial-extension}
\norm{q}_{L^2(K)}^2
\le\norm{q}_{L^2(K\cap\Om)}^2+\norm{q}_{L^2(\omega_K^{\mathrm{core}})}^2
\lesssim\norm{q}_{L^2(\omega_K\cap\Om)}^2.
\end{equation}
Splitting $\nabla v_h=\nabla\Pi_K^\nabla v_h+\nabla(v_h-\Pi_K^\nabla v_h)$ and applying~\eqref{eq:local-polynomial-extension} componentwise to $\nabla\Pi_K^\nabla v_h$ yields~\eqref{eq:local-gradient-control}:
\begin{align*}
\norm{\nabla v_h}_{L^2(K)}^2
&\lesssim\norm{\nabla\Pi_K^\nabla v_h}_{L^2(K)}^2+\norm{\nabla(v_h-\Pi_K^\nabla v_h)}_{L^2(K)}^2\\
&\lesssim\norm{\nabla\Pi_K^\nabla v_h}_{L^2(\omega_K\cap\Om)}^2+s_h^K(v_h,v_h)
\lesssim\norm{\nabla v_h}_{L^2(\omega_K\cap\Om)}^2+s_h^K(v_h,v_h).
\end{align*}

To prove~\eqref{eq:local-L2-control}, we establish a uniform Poincar\'e inequality on~$\omega_K$. If $h_K^{\mathrm{out}}=0$, then $\omega_K=\operatorname{int}K$ and the standard element estimate applies. Assume therefore that $h_K^{\mathrm{out}}>0$, set $S:=\omega_K^{\mathrm{core}}\cap\Om$, and consider $U:=\operatorname{int}K\cup S$. In local graph coordinates with vertical axis~$\boldsymbol d_K$, each vertical fiber of~$S$ lies immediately below~$\Gamma$. If that fiber meets $\operatorname{int}K$ below~$\Gamma$, it connects to $\operatorname{int}K$ inside~$S$. Otherwise, by definition of the relatively open base~$B_K$, the vertical line through that fiber contains a point of $\operatorname{int}K$ above~$\Gamma$. Join that exterior point by a line segment in $\operatorname{int}K$ to a fixed point of $\operatorname{int}K\cap\Om$, stopping at its first intersection with~$\Gamma$. Projecting this exterior segment along~$\boldsymbol d_K$ onto~$\Gamma$ gives a path in~$B_K$ that ends in $\operatorname{int}K$. Shifting this projected path inward by a small $\delta\in(0,\rho h_K^{\mathrm{out}})$ yields a path in~$S$ that meets $\operatorname{int}K$, to which the original point of~$S$ connects along its fiber. Every component of~$S$ therefore meets $\operatorname{int}K$, so the open set~$U$ is connected.

Because the interior of every $T\in\T_K^{\mathrm{patch}}$ intersects~$U$ and paths in~$U$ can be perturbed off the codimension-two mesh skeleton, $\T_K^{\mathrm{patch}}$ is face-connected through $(d-1)$-dimensional facets. By the cylindrical bound of Section~\ref{sec:patch-construction}, shape regularity, and $h_T\simeq h_\Gamma$ on~$\T_K^{\mathrm{patch}}$,
\[
N_K:=\#\T_K^{\mathrm{patch}}\lesssim 1+\rho h_K^{\mathrm{out}}/h_\Gamma\lesssim 1+\rho.
\]
Let $E_K$ denote the set of unordered pairs $\{T,T'\}\subset\T_K^{\mathrm{patch}}$ sharing a $(d-1)$-dimensional facet. For $v\in H^1(\omega_K)$, define the element averages $m_T:=|T|^{-1}\int_T v$ ($T\in\T_K^{\mathrm{patch}}$) and $\bar m:=N_K^{-1}\sum_{T\in\T_K^{\mathrm{patch}}}m_T$. Elementwise Poincar\'e and trace inequalities give, for every $\{T,T'\}\in E_K$,
\[
\sum_{T\in\T_K^{\mathrm{patch}}}\norm{v-m_T}_{L^2(T)}^2\lesssim h_\Gamma^2\norm{\nabla v}_{L^2(\omega_K)}^2,
\qquad
|m_T-m_{T'}|^2\lesssim h_\Gamma^{2-d}\norm{\nabla v}_{L^2(T\cup T')}^2.
\]
Summing differences along face-connected paths of length at most $N_K-1$ gives
\[
\sum_{T\in\T_K^{\mathrm{patch}}}|m_T-\bar m|^2
\le N_K^2\sum_{\{T,T'\}\in E_K}|m_T-m_{T'}|^2.
\]
Since each simplex has at most $d+1$ facet neighbors and $|T|\simeq h_\Gamma^d$, the patch mean $\bar v_{\omega_K}:=|\omega_K|^{-1}\int_{\omega_K}v$ satisfies
\[
\norm{v-\bar v_{\omega_K}}_{L^2(\omega_K)}^2
\le\norm{v-\bar m}_{L^2(\omega_K)}^2
\lesssim N_K^2h_\Gamma^2\norm{\nabla v}_{L^2(\omega_K)}^2.
\]
Applying this bound to the zero-mean residual $v_h-\Pi_K^\nabla v_h$ and invoking~\eqref{eq:patch-scales} gives
\[
\norm{v_h-\Pi_K^\nabla v_h}_{L^2(\omega_K)}^2
\lesssim(1+\rho)^2h_\Gamma^2\norm{\nabla(v_h-\Pi_K^\nabla v_h)}_{L^2(\omega_K)}^2
\lesssim s_h^K(v_h,v_h).
\]
Combining this estimate with~\eqref{eq:local-polynomial-extension} for $\Pi_K^\nabla v_h$ and the triangle inequality yields
\[
\norm{v_h}_{L^2(K)}^2
\lesssim\norm{\Pi_K^\nabla v_h}_{L^2(\omega_K\cap\Om)}^2+\norm{v_h-\Pi_K^\nabla v_h}_{L^2(\omega_K)}^2
\lesssim\norm{v_h}_{L^2(\omega_K\cap\Om)}^2+s_h^K(v_h,v_h).
\]
\end{proof}

\subsection{Global extension estimates}

Summing the local bounds of Lemma~\ref{lem:local-extension} over all cut elements requires a uniform bound on the patch-overlap multiplicity $N_{\mathrm{ov}}(\boldsymbol{x}):=\#\{K\in\T_h^\Gamma:\boldsymbol{x}\in\omega_K\}$ for $\boldsymbol{x}\in\Om_h$.

\begin{lemma}[Uniform patch overlap]\label{lem:patch-overlap}
Under~\eqref{eq:patch-scales}, there exists $C_{\mathrm{ov}}\ge1$, independent of $h$, $h_\Gamma$, $p$, $\rho$, and the cut position, such that $N_{\mathrm{ov}}(\boldsymbol{x})\le C_{\mathrm{ov}}$ for all $\boldsymbol{x}\in\Om_h$.
\end{lemma}

\begin{proof}
By~\eqref{eq:patch-scales}, every patch lies in~$\Om_\Gamma$. Fix $\boldsymbol{x}^\star\in\Om_\Gamma$ and any $K\in\T_h^\Gamma$ with $\boldsymbol{x}^\star\in\omega_K$. Because $\enorm{\boldsymbol{z}-\boldsymbol{x}_{\Gamma,K}}\lesssim h_\Gamma$ for all $\boldsymbol{z}\in B_K$ by~\eqref{eq:directional-thickness-bound}, the patch construction furnishes $t^\star$ with $|t^\star|\le(1+\rho)h_K^{\mathrm{out}}<r_\Gamma$ such that $\boldsymbol{x}_K^\star:=\boldsymbol{x}_{\Gamma,K}+t^\star\boldsymbol{d}_K$ satisfies $\enorm{\boldsymbol{x}^\star-\boldsymbol{x}_K^\star}\lesssim h_\Gamma$. Since $\pi_\Gamma(\boldsymbol{x}_K^\star)=\boldsymbol{x}_{\Gamma,K}$ and $\pi_\Gamma$ is Lipschitz on~$\Om_\Gamma$,
\[
\enorm{\pi_\Gamma(\boldsymbol{x}^\star)-\boldsymbol{x}_{\Gamma,K}}
=\enorm{\pi_\Gamma(\boldsymbol{x}^\star)-\pi_\Gamma(\boldsymbol{x}_K^\star)}
\lesssim\enorm{\boldsymbol{x}^\star-\boldsymbol{x}_K^\star}\lesssim h_\Gamma.
\]
All such cut elements~$K$ therefore lie within an $O(h_\Gamma)$ ball centered at $\pi_\Gamma(\boldsymbol{x}^\star)$, so shape regularity and~\eqref{eq:boundary-mesh} yield $N_{\mathrm{ov}}(\boldsymbol{x}^\star)\le C_{\mathrm{ov}}$.
\end{proof}

\begin{lemma}[Global extension estimates]\label{cor:gradient-extension}
Assume~\eqref{eq:patch-scales} and $\rho\ge c_*p^2$. Every $v_h\in\V$ satisfies
\begin{align}
\norm{\nabla v_h}_{L^2(\Om_h)}^2
&\lesssim\norm{\nabla v_h}_{L^2(\Om)}^2+s_h(v_h,v_h),
\label{eq:global-gradient-control}\\
\norm{v_h}_{L^2(\Om_h)}^2
&\lesssim\norm{v_h}_{L^2(\Om)}^2+s_h(v_h,v_h).
\label{eq:global-L2-control}
\end{align}
\end{lemma}

\begin{proof}
Sum~\eqref{eq:local-gradient-control} and~\eqref{eq:local-L2-control} over $K\in\T_h^\Gamma$, apply Lemma~\ref{lem:patch-overlap}, and add the interior elements $\T_h^i$.
\end{proof}

\subsection{Coercivity and continuity}

\begin{lemma}[Cut inverse trace estimate {\cite[Lemma~3.1(ii)]{WuXiao2019}}]\label{lem:cut-inverse-trace}
Under~\eqref{eq:patch-scales} with sufficiently small fixed $c_{\mathrm{geo}}$, every $K\in\T_h^\Gamma$ satisfies
\begin{equation}\label{eq:cut-inverse-trace}
\norm{q}_{L^2(\Gamma_K)}^2
\lesssim\frac{p^2}{h_K}\norm{q}_{L^2(K)}^2
\qquad\forall q\in\PP_p(K).
\end{equation}
\end{lemma}
Although~\cite{WuXiao2019} assumes a $C^2$ interface, its proof uses only local $C^{1,1}$ graph bounds and applies unchanged here.

\begin{lemma}[Coercivity and continuity]\label{lem:coercivity}
Assume~\eqref{eq:patch-scales} and $\rho\ge c_*p^2$. For sufficiently large fixed~$\gamma_D$, independent of mesh sizes, $p$, and the cut position,
\begin{equation}\label{eq:coercivity}
A_h(v_h,v_h)\ge\half\Anorm{v_h}^2\quad\forall v_h\in\V,
\qquad
|A_h(w_h,v_h)|\lesssim\Anorm{w_h}\Anorm{v_h}\quad\forall w_h,v_h\in\V.
\end{equation}
\end{lemma}

\begin{proof}
Applying Lemma~\ref{lem:cut-inverse-trace} to $\nabla v_h$ and invoking~\eqref{eq:global-gradient-control} gives
\begin{equation}\label{eq:discrete-normal-flux}
\sum_{K\in\T_h^\Gamma}\frac{h_K}{p^2}\norm{\partial_{\boldsymbol{n}} v_h}_{L^2(\Gamma_K)}^2
\le C_{\mathrm{tr}}\bigl(\norm{\nabla v_h}_{L^2(\Om)}^2+s_h(v_h,v_h)\bigr),
\end{equation}
with $C_{\mathrm{tr}}>0$ independent of mesh sizes, $p$, $\gamma_D$, and the cut position. Weighted Cauchy--Schwarz yields
\begin{align*}
2\sum_{K\in\T_h^\Gamma}\bigl|(\partial_{\boldsymbol{n}} v_h,v_h)_{L^2(\Gamma_K)}\bigr|
&\le\sqrt{C_{\mathrm{tr}}/\gamma_D}\,\Anorm{v_h}^2,\\
\sum_{K\in\T_h^\Gamma}\bigl|(\partial_{\boldsymbol n}w_h,v_h)_{L^2(\Gamma_K)}\bigr|
&\lesssim\Anorm{w_h}\Anorm{v_h}.
\end{align*}
Hence $A_h(v_h,v_h)\ge(1-\sqrt{C_{\mathrm{tr}}/\gamma_D})\Anorm{v_h}^2$, so $\gamma_D\ge4C_{\mathrm{tr}}$ gives coercivity. Interchanging $w_h$ and $v_h$ and applying Cauchy--Schwarz to the remaining terms gives continuity.
\end{proof}

\begin{lemma}[Discrete Poincar\'e inequality]\label{cor:discrete-poincare}
Under the assumptions of Lemma~\ref{lem:coercivity}, every $v_h\in\V$ satisfies
\[
\norm{v_h}_{L^2(\Om_h)}^2\lesssim\Anorm{v_h}^2\lesssim A_h(v_h,v_h).
\]
\end{lemma}

\begin{proof}
By~\eqref{eq:global-L2-control} and the Poincar\'e--Friedrichs inequality on~$\Om$, together with $h_K\le h_\Gamma\lesssim1$ on the boundary partition $\{\Gamma_K\}$,
\begin{align*}
\norm{v_h}_{L^2(\Om_h)}^2
&\lesssim\norm{\nabla v_h}_{L^2(\Om)}^2+s_h(v_h,v_h)+\norm{v_h}_{L^2(\Gamma)}^2,\\
\norm{v_h}_{L^2(\Gamma)}^2
&\le\frac{h_\Gamma}{\gamma_Dp^2}\sum_{K\in\T_h^\Gamma}\frac{\gamma_Dp^2}{h_K}\norm{v_h}_{L^2(\Gamma_K)}^2\lesssim\Anorm{v_h}^2,
\end{align*}
and Lemma~\ref{lem:coercivity} concludes the proof.
\end{proof}

\subsection{Approximation and error estimates}\label{sec:error-estimates}\label{sec:consistency-approximation}

Set $H:=\max\{h,\rho h_\Gamma\}$. For $w\in H^1(\Om_h)$ with $w|_K\in H^{3/2+\epsilon}(K)$ on every $K\in\T_h$ (fixed $0<\epsilon\le1/2$), extend $a_h$, $s_h$, $A_h$, and $\Anorm{\cdot}$ by the same formulas and set
\[
\Anorm{w}_*^2:=\Anorm{w}^2+\sum_{K\in\T_h^\Gamma}\frac{h_K}{p^2}\norm{\partial_{\boldsymbol n}w}_{L^2(\Gamma_K)}^2.
\]
By~\eqref{eq:discrete-normal-flux} and Lemma~\ref{lem:coercivity}, $\Anorm{\cdot}$ and $\Anorm{\cdot}_*$ are uniformly equivalent on~$\V$, with $\Anorm{v_h}_*^2\le(1+C_{\mathrm{tr}})\Anorm{v_h}^2\le 2(1+C_{\mathrm{tr}})A_h(v_h,v_h)$ for all $v_h\in\V$. Let $u^e$ be a bounded Sobolev extension of~$u$ to~$\R^d$, and set $u_I:=(I_hu^e)|_{\Om_h}$, where $I_h$ is the conforming $hp$ quasi-interpolant of \cite[Corollary~3.5]{KarkulikMelenk2015} on~$\widetilde\T_h$.

\begin{lemma}[Approximation estimates]\label{lem:approximation}
Assume~\eqref{eq:patch-scales} and $\rho\ge c_*p^2$. If $u\in H^m(\Om)$ for a fixed integer $2\le m\le p+1$, then
\begin{equation}\label{eq:error-interpolation}
\Anorm{u^e-u_I}_*+s_h(u^e,u^e)^{1/2}
\lesssim\left(\frac{H}p\right)^{m-1}\norm{u}_{H^m(\Om)},
\end{equation}
with implied constant depending on~$m$ but independent of $h$, $h_\Gamma$, $p$, $\rho$, and the cut position.
\end{lemma}

\begin{proof}
Set $\eta:=u^e-u_I$. Local quasi-interpolation bounds for~$I_h$, bounded overlap of the quasi-interpolation patches, and extension stability give
\[
\sum_{T\in\T_h}\norm{\eta}_{H^j(T)}^2
\lesssim\left(\frac{h}{p}\right)^{2(m-j)}\norm{u}_{H^m(\Om)}^2,
\qquad j=0,1,2.
\]
Combining the multiplicative trace inequality \cite[Lemma~3.1(i)]{WuXiao2019} with these local bounds on~$\T_h^b$ yields
\[
\sum_{K\in\T_h^\Gamma}\Bigl(\frac{p^2}{h_K}\norm{\eta}_{L^2(\Gamma_K)}^2
+\frac{h_K}{p^2}\norm{\partial_{\boldsymbol n}\eta}_{L^2(\Gamma_K)}^2\Bigr)
\lesssim p\left(\frac{h_\Gamma}{p}\right)^{2m-2}\norm{u}_{H^m(\Om)}^2.
\]
By gradient orthogonality of $\Pi_K^\nabla$, Lemma~\ref{lem:patch-overlap}, and~\eqref{eq:boundary-mesh},
\[
s_h(\eta,\eta)\le\gamma_s\sum_{K\in\T_h^\Gamma}\norm{\nabla\eta}_{L^2(\omega_K)}^2
\lesssim\left(\frac{h_\Gamma}p\right)^{2m-2}\norm{u}_{H^m(\Om)}^2,
\]
so that $\Anorm{\eta}_*^2\lesssim\bigl((h/p)^{2m-2}+p(h_\Gamma/p)^{2m-2}\bigr)\norm{u}_{H^m(\Om)}^2$.

By Section~\ref{sec:patch-construction}, each $\omega_K$ lies in a $\boldsymbol d_K$-aligned box $Q_K$ of transverse side lengths $O(h_K)$ and axial length $O(h_K+\rho h_K^{\mathrm{out}})$, with uniformly bounded overlap across $K\in\T_h^\Gamma$ as in Lemma~\ref{lem:patch-overlap}. Minimality of $\Pi_K^\nabla$ and Lemma~\ref{lem:box-approximation} on~$Q_K$ yield
\begin{align}
s_h(u^e,u^e)
&\le\gamma_s\sum_{K\in\T_h^\Gamma}\inf_{q\in\PP_p(Q_K)}\norm{\nabla(u^e-q)}_{L^2(Q_K)}^2\nonumber\\
&\lesssim\sum_{K\in\T_h^\Gamma}\left(\frac{h_K+\rho h_K^{\mathrm{out}}}{p}\right)^{2m-2}|u^e|_{H^m(Q_K)}^2.
\label{eq:local-stabilization-approximation}
\end{align}
Since $\rho\ge c_*p^2$ and $m\ge2$ imply $p\,h_\Gamma^{2m-2}\lesssim(\rho h_\Gamma)^{2m-2}\le H^{2m-2}$, bounded overlap of $\{Q_K\}$ and extension stability prove~\eqref{eq:error-interpolation}.
\end{proof}

\begin{theorem}[Energy and $L^2$ error estimates]\label{thm:error-estimates}
Under the hypotheses of Lemma~\ref{lem:coercivity}, let $u\in H^m(\Om)$ for a fixed integer $2\le m\le p+1$. Then
\begin{equation}\label{eq:error-estimates}
\Anorm{u^e-u_h}+\frac{p}H\norm{u-u_h}_{L^2(\Om)}
\lesssim\left(\frac{H}p\right)^{m-1}\norm{u}_{H^m(\Om)},
\end{equation}
with implied constant depending on~$m$ but independent of $h$, $h_\Gamma$, $p$, $\rho$, and the cut position.
\end{theorem}

\begin{proof}
Decompose the error as $e:=u^e-u_h=\eta+\xi$ with $\eta:=u^e-u_I$ and $\xi:=u_I-u_h\in\V$. Integration by parts gives $a_h(u^e,v_h)=\ell_h(v_h)$, so~\eqref{eq:discrete-problem} implies the weak consistency relation
\begin{equation}\label{eq:weak-consistency}
A_h(e,v_h)=s_h(u^e,v_h)
\qquad\forall v_h\in\V.
\end{equation}
Choosing $v_h=\xi$ and using coercivity in $\Anorm{\cdot}_*$ together with Cauchy--Schwarz give
\[
\Anorm{\xi}_*^2
\lesssim A_h(\xi,\xi)
=-A_h(\eta,\xi)+s_h(u^e,\xi)
\lesssim\bigl(\Anorm{\eta}_*+s_h(u^e,u^e)^{1/2}\bigr)\Anorm{\xi}_*.
\]
The triangle inequality and~\eqref{eq:error-interpolation} then yield $\Anorm{e}_*\lesssim(H/p)^{m-1}\norm{u}_{H^m(\Om)}$.

For the $L^2$ estimate, let $z$ solve the dual problem $-\Delta z=e$ in~$\Om$ with $z=0$ on~$\Gamma$; elliptic regularity on the $C^{1,1}$ domain~$\Om$ gives $\norm{z}_{H^2(\Om)}\lesssim\norm{e}_{L^2(\Om)}$ \cite[Theorem~2.4.2.5]{Grisvard2011}. Let $z^e$ be a bounded Sobolev extension of~$z$ to~$\R^d$ and set $z_I:=(I_hz^e)|_{\Om_h}$. Integration by parts gives $a_h(e,z^e)=(e,-\Delta z)_{L^2(\Om)}=\norm{e}_{L^2(\Om)}^2$. Applying~\eqref{eq:weak-consistency} with $v_h=z_I$, we obtain
\begin{align*}
\norm{e}_{L^2(\Om)}^2
&=a_h(e,z^e-z_I)+A_h(e,z_I)-s_h(e,z_I)=a_h(e,z^e-z_I)+s_h(u_h,z_I)\\
&\lesssim\bigl(\Anorm{e}_*+s_h(u^e,u^e)^{1/2}\bigr)\bigl(\Anorm{z^e-z_I}_*+s_h(z_I,z_I)^{1/2}\bigr).
\end{align*}
Applying~\eqref{eq:error-interpolation} with $m=2$ to~$z$ yields
\[
\Anorm{z^e-z_I}_*+s_h(z_I,z_I)^{1/2}
\le 2\Anorm{z^e-z_I}_*+s_h(z^e,z^e)^{1/2}
\lesssim\frac{H}{p}\norm{z}_{H^2(\Om)}
\lesssim\frac{H}{p}\norm{e}_{L^2(\Om)}.
\]
Combining this bound with the energy estimate proves~\eqref{eq:error-estimates}.
\end{proof}

\begin{corollary}[Error bounds at the mesh scale]\label{cor:boundary-refinement}
Under the assumptions of Theorem~\ref{thm:error-estimates}:
\begin{enumerate}
\item[(i)] If $\rho h_\Gamma\lesssim h$, then $\Anorm{u^e-u_h}\lesssim(h/p)^{m-1}\norm{u}_{H^m(\Om)}$.
\item[(ii)] If $\rho h_K^{\mathrm{out}}\lesssim h_\Gamma$ for all $K\in\T_h^\Gamma$, then
\[
\Anorm{u^e-u_h}\lesssim\biggl(\left(\frac{h}p\right)^{m-1}+\sqrt p\left(\frac{h_\Gamma}{p}\right)^{m-1}\biggr)\norm{u}_{H^m(\Om)}.
\]
\end{enumerate}
For $\rho\simeq p^2$, condition~\textup{(i)} holds under boundary refinement $h_\Gamma\lesssim h/p^2$, whereas~\textup{(ii)} holds when every cut element has small exterior thickness $h_K^{\mathrm{out}}\lesssim h_\Gamma/p^2$.
\end{corollary}

\begin{proof}
Part~(i) follows directly from $H\simeq h$ in~\eqref{eq:error-estimates}. Under~(ii), \eqref{eq:local-stabilization-approximation} and the proof of Lemma~\ref{lem:approximation} bound $\Anorm{u^e-u_I}_*+s_h(u^e,u^e)^{1/2}$ by the stated right-hand side, and the energy step of Theorem~\ref{thm:error-estimates} gives~(ii).
\end{proof}

\section{\texorpdfstring{$L^2$}{L2} conditioning analysis}\label{sec:L2-conditioning}

\subsection{\texorpdfstring{$L^2$}{L2} condition number estimate}

Define the basis-independent $L^2$ condition number of $A_h$ by
\[
\kappa_{L^2}(A_h)
:=\Bigl(\sup_{0\ne v_h\in\V}\frac{A_h(v_h,v_h)}{\norm{v_h}_{L^2(\Om_h)}^2}\Bigr)
  \Bigl(\inf_{0\ne v_h\in\V}\frac{A_h(v_h,v_h)}{\norm{v_h}_{L^2(\Om_h)}^2}\Bigr)^{-1}.
\]

\begin{theorem}[$L^2$ condition number]\label{lm:condition}
Under the assumptions of Lemma~\ref{lem:coercivity},
\begin{equation}\label{eq:condition}
\kappa_{L^2}(A_h)\lesssim\frac{p^4}{h_{\min}^2},
\end{equation}
with implied constant independent of $h$, $h_{\min}$, $p$, and the cut position.
\end{theorem}

\begin{proof}
Lemma~\ref{cor:discrete-poincare} gives $\norm{v_h}_{L^2(\Om_h)}^2\lesssim A_h(v_h,v_h)$. Conversely, Lemma~\ref{lem:coercivity}, gradient orthogonality of $\Pi_K^\nabla$, Lemma~\ref{lem:patch-overlap}, the standard simplex polynomial inverse inequality, and~\eqref{eq:cut-inverse-trace} yield
\[
A_h(v_h,v_h)
\lesssim\norm{\nabla v_h}_{L^2(\Om_h)}^2+\sum_{K\in\T_h^\Gamma}\frac{p^2}{h_K}\norm{v_h}_{L^2(\Gamma_K)}^2
\lesssim\frac{p^4}{h_{\min}^2}\norm{v_h}_{L^2(\Om_h)}^2.
\]
Taking the ratio gives~\eqref{eq:condition}.
\end{proof}

\subsection{Perturbation estimate}

Given any basis $\{\varphi_i\}_{i=1}^N$ of~$\V$, define the entries $A_{ij}:=A_h(\varphi_j,\varphi_i)$, $M_{ij}:=(\varphi_j,\varphi_i)_{L^2(\Om_h)}$, and $b_i:=\ell_h(\varphi_i)$. Consider the discrete system $A\boldsymbol u=\boldsymbol b\ne\boldsymbol 0$ for $u_h=\sum_{i=1}^N u_i\varphi_i$, together with a perturbed system $(A+\Delta A)\widehat{\boldsymbol u}=\boldsymbol b+\Delta\boldsymbol b$ defining $\widehat u_h=\sum_{i=1}^N\widehat u_i\varphi_i\in\V$. With $\kappa_2(X):=\norm{X}_2\norm{X^{-1}}_2$, set
\begin{align*}
B&:=M^{-1/2}AM^{-1/2}, &
\Delta B&:=M^{-1/2}\Delta AM^{-1/2},\\
\eta_B&:=\frac{\norm{\Delta B}_2}{\norm{B}_2}, &
\eta_g&:=\frac{\enorm{M^{-1/2}\Delta\boldsymbol b}}{\enorm{M^{-1/2}\boldsymbol b}}.
\end{align*}

\begin{corollary}[$L^2$ perturbation estimate]\label{lem:L2-perturbation}
Under the assumptions of Theorem~\ref{lm:condition}, if $\kappa_{L^2}(A_h)\eta_B<1$, then
\begin{equation}\label{eq:L2-perturbation}
\frac{\norm{\widehat u_h-u_h}_{L^2(\Om_h)}}{\norm{u_h}_{L^2(\Om_h)}}
\lesssim\frac{p^4}{h_{\min}^2}\,\frac{\eta_B+\eta_g}{1-\kappa_{L^2}(A_h)\eta_B}.
\end{equation}
\end{corollary}

\begin{proof}
Define $\boldsymbol y:=M^{1/2}\boldsymbol u$ and $\boldsymbol e:=M^{1/2}(\widehat{\boldsymbol u}-\boldsymbol u)$. Then $\kappa_2(B)=\kappa_{L^2}(A_h)$ and $\enorm{\boldsymbol e}/\enorm{\boldsymbol y}=\norm{\widehat u_h-u_h}_{L^2(\Om_h)}/\norm{u_h}_{L^2(\Om_h)}$. Subtracting the two systems gives $(B+\Delta B)\boldsymbol e=M^{-1/2}\Delta\boldsymbol b-\Delta B\boldsymbol y$. Since $\norm{B^{-1}\Delta B}_2\le\kappa_2(B)\eta_B<1$ and $\enorm{M^{-1/2}\Delta\boldsymbol b}=\eta_g\enorm{B\boldsymbol y}$, a Neumann-series bound yields
\[
\frac{\enorm{\boldsymbol e}}{\enorm{\boldsymbol y}}
\le\norm{(B+\Delta B)^{-1}}_2\norm{B}_2(\eta_B+\eta_g)
\le\frac{\kappa_2(B)(\eta_B+\eta_g)}{1-\kappa_2(B)\eta_B},
\]
and Theorem~\ref{lm:condition} gives~\eqref{eq:L2-perturbation}.
\end{proof}

\begin{remark}
In terms of $\varepsilon_A:=\norm{\Delta A}_2/\norm{A}_2$ and $\varepsilon_b:=\enorm{\Delta\boldsymbol b}/\enorm{\boldsymbol b}$, one has $\eta_B\le\kappa_2(M)\varepsilon_A$ and $\eta_g\le\kappa_2(M)^{1/2}\varepsilon_b$, so a well-conditioned mass matrix keeps $\eta_B$ and $\eta_g$ proportional to $\varepsilon_A$ and $\varepsilon_b$.
\end{remark}

\section{\texorpdfstring{$\ell^2$}{ell2} conditioning analysis in a compatible nodal basis}\label{sec:ell2-conditioning}

Theorem~\ref{lm:condition} controls the operator condition number in the $L^2(\Om_h)$ metric. To bound the Euclidean condition number of the unpreconditioned stiffness matrix~$A$ in our conforming Lagrange basis, we relate nodal values to polynomial norms using constants that grow at most polynomially in~$p$. We construct this basis of~$\V$ for every $p\ge1$ by maximizing determinants in face and interior bubble spaces, without relying on unproven assumptions about the face distribution of simplex Fekete points.

\subsection{Compatible nodes on the reference simplex}\label{sec:compatible-reference}

Let $d=2,3$, $p\ge1$, and $\widehat K:=\{\boldsymbol{x}\in\R^d:x_j\ge0,\ \sum_{j=1}^d x_j\le1\}$. For any $r$-simplex~$F$ ($1\le r\le d$) with barycentric coordinates $\lambda_0^F,\ldots,\lambda_r^F$, define
\begin{align*}
b_F&:=\prod_{j=0}^r\lambda_j^F,
\qquad
m_r:=\binom{p-1}{r},\\
B_p(F)&:=\{q\in\PP_p(F):q|_{\partial F}=0\}=b_F\PP_{p-r-1}(F),
\end{align*}
with $B_p(F)=\{0\}$ and $m_r=0$ when $p\le r$.

\begin{definition}[Compatible nodal set]\label{def:compatible-nodes}
For each $1\le r\le d$ with $m_r>0$, fix a reference $r$-simplex~$F$ and a basis $\{\varphi_j\}_{j=1}^{m_r}$ of $B_p(F)$, and choose an $m_r$-point template maximizing
\begin{equation}\label{eq:bubble-maximization}
\left|\det[\varphi_j(z_i)]_{i,j=1}^{m_r}\right|
\quad\text{over }(z_1,\ldots,z_{m_r})\in F^{m_r},
\end{equation}
taking the interior Gauss--Lobatto--Legendre (GLL) nodes when $r=1$. The nodal set $\mathcal X_p$ on $\widehat K$ consists of its vertices together with the affine images of these templates in the relative interiors of all edges, triangular facets (when $d=3$), and $\widehat K$ itself. The affine maps use a fixed vertex ordering (increasing global vertex index on a mesh), and no interior nodes are added on an $r$-face if $m_r=0$.
\end{definition}

By compactness, a maximum in~\eqref{eq:bubble-maximization} exists, and multiplying an interior unisolvent set for $\PP_{p-r-1}(F)$ by $b_F>0$ shows that it is strictly positive. Hence the maximizing nodes are distinct, lie in $\operatorname{int}F$, and do not depend on the chosen basis of $B_p(F)$. One-row replacement in~\eqref{eq:bubble-maximization} implies that the bubble cardinal polynomials satisfy
\begin{equation}\label{eq:bubble-cardinal}
\beta_{F,i}\in B_p(F),\qquad
\beta_{F,i}(z_j)=\delta_{ij},\qquad
\norm{\beta_{F,i}}_{L^\infty(F)}\le1.
\end{equation}
For $r=1$, the interior GLL nodes satisfy~\eqref{eq:bubble-maximization}. Indeed, Fej\'er's inequality \cite[Eq.~(46)]{Fejer1932} and Hadamard's inequality imply full interval Fekete optimality, and fixing both endpoints factors the Vandermonde determinant into a nonzero constant times the bubble determinant.

\begin{remark}[Computation of interior nodes]\label{rem:computation-of-nodes}
For $r=2,3$ with $m_r>0$, candidate maximizers of~\eqref{eq:bubble-maximization} can be computed by adapting the constrained steepest-ascent method and Newton iteration of \cite[Section~4.1 and Appendix~I]{TaylorWingateVincent2000} to the bubble determinant. The interior points of the degree-$p$ barycentric lattice on~$F$ provide an initial unisolvent set.
\end{remark}

\begin{lemma}[Unisolvence and face compatibility]\label{lem:compatible-faces}
The set $\mathcal X_p$ has $N_p=\binom{p+d}{d}$ nodes and is unisolvent for $\PP_p(\widehat K)$; its restriction to each closed $s$-face is unisolvent for $\PP_p$ with $\binom{p+s}{s}$ nodes. On a conforming simplicial mesh, shared faces receive matching nodes, yielding a conforming Lagrange basis of~$\V$.
\end{lemma}

\begin{proof}
Each closed $s$-face contains $\sum_{r=0}^s\binom{s+1}{r+1}\binom{p-1}{r}=\binom{p+s}{s}$ nodes. By induction on~$s$, if $q\in\PP_p(F)$ vanishes on $\mathcal X_p\cap F$, then $q|_{\partial F}=0$ by the induction hypothesis, so $q\in B_p(F)$, and nonsingularity of~\eqref{eq:bubble-maximization} (or $B_p(F)=\{0\}$) gives $q=0$. Because every shared face receives the same ordered template via global vertex ordering, face unisolvence enforces inter-element continuity on~$\overline{\Om_h}$.
\end{proof}

\begin{lemma}[Norm estimates for compatible nodal coefficients]\label{lem:compatible-reference}
For $\mathcal X_p$ as in Definition~\ref{def:compatible-nodes} and every $q\in\PP_p(\widehat K)$, with implied constants independent of~$p$,
\begin{align}
\sum_{x\in\mathcal X_p}|q(x)|^2
&\lesssim p^d\bigl(\norm{q}_{L^2(\widehat K)}^2+\norm{\nabla q}_{L^2(\widehat K)}^2\bigr),
\label{eq:compatible-sampling}\\
\norm{q}_{L^\infty(\widehat K)}^2
&\lesssim p^{d^2-2}\sum_{x\in\mathcal X_p}|q(x)|^2,
\label{eq:compatible-inverse}\\
\norm{\nabla q}_{L^2(\widehat K)}^2+p^2\norm{q}_{L^\infty(\widehat K)}^2
&\lesssim p^{d^2}(1+\log p)\sum_{x\in\mathcal X_p}|q(x)|^2.
\label{eq:compatible-energy}
\end{align}
\end{lemma}
The proof is deferred to Appendix~\ref{app:compatible-nodal-proof}. Taking $q=1$ shows that the factor $p^d$ in~\eqref{eq:compatible-sampling} is sharp.

\begin{remark}[Fekete optimality in $\PP_p(\widehat K)$]\label{rem:exact-fekete-bounds}
If $\mathcal X_p=\{z_1,\ldots,z_{N_p}\}$ maximizes the full Vandermonde determinant
\begin{equation}\label{eq:fekete-maximization}
\left|\det[\varphi_j(z_i)]_{i,j=1}^{N_p}\right|
\quad\text{over }(z_1,\ldots,z_{N_p})\in\widehat K^{N_p},
\end{equation}
then every Lagrange cardinal polynomial satisfies $\norm{\ell_i}_{L^\infty(\widehat K)}\le1$, so that
\[
\norm{q}_{L^\infty(\widehat K)}^2\le N_p\sum_{i=1}^{N_p}|q(z_i)|^2\lesssim p^d\sum_{i=1}^{N_p}|q(z_i)|^2.
\]
For $d=3$, this sharpens~\eqref{eq:compatible-inverse} and improves the factor in~\eqref{eq:compatible-energy} to $p^{d+2}(1+\log p)$. Full Fekete face compatibility is supported numerically on triangles \cite{TaylorWingateVincent2000} and proved for $p=3$ on tetrahedra \cite[Proposition~3.1]{Bos2023}.
\end{remark}

\subsection{\texorpdfstring{$\ell^2$}{ell2} condition number estimate}\label{sec:compatible-assembly}

Let $\{\psi_i^{\mathrm X}\}_{i=1}^N$ be the global Lagrange basis of~$\V$ associated with Definition~\ref{def:compatible-nodes}, and assemble $A_{ij}:=A_h(\psi_j^{\mathrm X},\psi_i^{\mathrm X})$. For $v_h=\sum_{i=1}^N v_i\psi_i^{\mathrm X}$ with global vector $\boldsymbol v=(v_i)_{i=1}^N$ and element nodal vectors $\boldsymbol v_T\in\R^{N_p}$, shape regularity bounds node valence, giving
\begin{equation}\label{eq:compatible-assembly}
\enorm{\boldsymbol v}^2\le\sum_{T\in\T_h}\enorm{\boldsymbol v_T}^2\lesssim\enorm{\boldsymbol v}^2.
\end{equation}

\begin{theorem}[$\ell^2$ condition number for compatible nodes]\label{thm:compatible-condition}
Under the assumptions of Lemma~\ref{lem:coercivity}, for $A$ assembled in the basis of Definition~\ref{def:compatible-nodes} and $d=2,3$,
\begin{equation}\label{eq:compatible-condition}
\kappa_2(A)\lesssim
\frac{p^{d(d+1)}(1+\log p)}{h_{\min}^2}
\left(\frac{h}{h_{\min}}\right)^{d-2},
\end{equation}
with implied constant independent of $h$, $h_{\min}$, $p$, and the cut position; the degree factors are $p^6(1+\log p)$ for $d=2$ and $p^{12}(1+\log p)$ for $d=3$.
\end{theorem}

\begin{proof}
It suffices to prove the two-sided Rayleigh-quotient bounds
\begin{equation}\label{eq:compatible-spectrum}
\frac{h_{\min}^d}{p^d}\enorm{\boldsymbol{v}}^2
\lesssim A_h(v_h,v_h)
\lesssim h^{d-2}p^{d^2}(1+\log p)\enorm{\boldsymbol{v}}^2.
\end{equation}
For the lower bound, affine scaling of~\eqref{eq:compatible-sampling}, summation over $T\in\T_h$ with $h_T\ge h_{\min}$ and $d\ge2$, \eqref{eq:compatible-assembly}, and Lemmas~\ref{cor:gradient-extension}, \ref{lem:coercivity}, and~\ref{cor:discrete-poincare} (noting $h_{\min}\le h_\Gamma\lesssim1$) yield
\begin{align*}
\enorm{\boldsymbol{v}}^2
&\le\sum_{T\in\T_h}\enorm{\boldsymbol{v}_T}^2
 \lesssim p^d\sum_{T\in\T_h}\bigl(h_T^{-d}\norm{v_h}_{L^2(T)}^2+h_T^{2-d}\norm{\nabla v_h}_{L^2(T)}^2\bigr)\\
&\lesssim p^dh_{\min}^{-d}\bigl(\norm{v_h}_{L^2(\Om_h)}^2+h_{\min}^2\norm{\nabla v_h}_{L^2(\Om_h)}^2\bigr)
 \lesssim p^dh_{\min}^{-d}A_h(v_h,v_h).
\end{align*}
For the upper bound, applying Lemma~\ref{lem:cut-inverse-trace} to $q\equiv1$ with $p=1$ gives $\meas_{d-1}(\Gamma_K)\lesssim h_K^{d-1}$. Combining Lemma~\ref{lem:coercivity}, gradient orthogonality of $\Pi_K^\nabla$, and Lemma~\ref{lem:patch-overlap} with affine scaling of~\eqref{eq:compatible-energy}, $h_T\le h$ ($d\ge2$), and~\eqref{eq:compatible-assembly} then yields
\begin{align*}
A_h(v_h,v_h)
&\lesssim\sum_{T\in\T_h}\norm{\nabla v_h}_{L^2(T)}^2+\sum_{K\in\T_h^\Gamma}\frac{p^2}{h_K}\norm{v_h}_{L^2(\Gamma_K)}^2\\
&\lesssim\sum_{T\in\T_h}\bigl(\norm{\nabla v_h}_{L^2(T)}^2+h_T^{d-2}p^2\norm{v_h}_{L^\infty(T)}^2\bigr)\\
&\lesssim\sum_{T\in\T_h}h_T^{d-2}p^{d^2}(1+\log p)\enorm{\boldsymbol{v}_T}^2
 \lesssim h^{d-2}p^{d^2}(1+\log p)\enorm{\boldsymbol{v}}^2.
\end{align*}
Taking the ratio of the extreme eigenvalues in~\eqref{eq:compatible-spectrum} proves~\eqref{eq:compatible-condition}.
\end{proof}

\section{Numerical experiments}\label{sec:numerics}

We compare the proposed patch stabilization (labeled Patch in the figures) with standard derivative-jump ghost-penalty stabilization (labeled GP) in deal.II \cite{BangerthHartmannKanschat2007} for problem~\eqref{eq:poisson} on
\[
\Om=\{\boldsymbol{x}\in\R^d:|\boldsymbol{x}|<0.8\},\qquad
\Om_0=(-1.4,1.4)^d,\qquad d=2,3,
\]
represented by the quadratic level-set function $\phi(\boldsymbol{x})=|\boldsymbol{x}|^2-0.8^2$. We take the manufactured solution $u(\boldsymbol{x})=\cos(2\pi\boldsymbol{a}_d\cdot\boldsymbol{x})$ with $f=4\pi^2d\,u$, $g=u|_\Gamma$, $\boldsymbol{a}_2=(1,-1)$, and $\boldsymbol{a}_3=(1,-1,1)$. Both methods use Nitsche parameter $\gamma_D=20$ and continuous $\PP_p$ Lagrange elements. For standard ghost-penalty stabilization, let $\mathcal F_h^\Gamma$ be the set of interior active facets incident to at least one cut element; following~\cite{StickoKreiss2019} with facet diameter $h_F:=\diam(F)$, we assemble
\[
s_h^{\mathrm{GP}}(w_h,v_h)
:=\sum_{F\in\mathcal F_h^\Gamma}\sum_{j=1}^p
\frac{\sqrt{3}\,h_F^{2j-1}}{2p^{2j+1}j!\sqrt{2j+1}}
\bigl(\jump{\partial_{\boldsymbol n_F}^j w_h},\jump{\partial_{\boldsymbol n_F}^j v_h}\bigr)_{L^2(F)}.
\]

To simplify patch selection in practice, the implementation approximates $\omega_K^{\mathrm{core}}\cap\Om$ in~\eqref{eq:core} by an oriented box aligned with $\boldsymbol n(\boldsymbol x_{\Gamma,K})$ at an anchor $\boldsymbol x_{\Gamma,K}\in K\cap\Gamma$. Its exterior depth $h_{K,\mathrm{box}}^{\mathrm{out}}$ and transverse span are measured in the tangent-plane coordinates of sampled points of~$K_{\mathrm{out}}$, and the box extends inward by $\rho h_{K,\mathrm{box}}^{\mathrm{out}}$. On each patch, \eqref{eq:patch-projection} is solved over total-degree Legendre gradients (excluding the constant mode) via compact SVD with relative singular-value threshold $10^{-13}$.

In two dimensions ($p\le10$), we use the tabulated approximate Fekete triangle nodes of \cite[Appendix~D.2.2.2]{KarniadakisSherwin2005}. In three dimensions ($p\le5$), we place these triangle nodes on all faces and compute approximate interior maximizers of~\eqref{eq:bubble-maximization} as described in Remark~\ref{rem:computation-of-nodes}. 

For cut-element quadrature, $\phi$ is interpolated by a $\PP_2$ finite element function, and each $d$-simplex is subdivided into $d+1$ multilinear hypercube charts. Saye's algorithm \cite{Saye2015} is then applied with a $2p$-point 1D Gauss--Legendre base rule, which is also used for cut-cell errors and 2D ghost-penalty facet integrals on~$\mathcal F_h^\Gamma$. Assembly on full triangles and on 3D ghost-penalty facets, mass matrices, and load vectors uses degree-$2p$ Witherden--Vincent rules \cite{WitherdenVincent2015}. On full tetrahedra, gradient products use the centroid rule for $p=1$ and degree-$(2p-2)$ Witherden--Vincent rules for $p\ge2$, while 3D full-cell errors use degree-$(2p+3)$ symmetric simplex rules.
We estimate $\kappa_2(A)$ and $\kappa_{L^2}(A_h)$ from the extreme eigenvalue moduli of $A$ and of the generalized eigenproblem $A\boldsymbol x=\lambda M\boldsymbol x$, where $M$ is the $\Om_h$ mass matrix. Extreme eigenvalues are computed by two-start reorthogonalized Lanczos iterations using PARDISO factorizations for inverse actions, and discretization errors are measured in the $L^2(\Om)$ norm and $H^1(\Om)$ seminorm.

\subsection{Two-dimensional experiments}\label{sec:numerical-accuracy-conditioning}

\begin{figure}[!htbp]
\centering
\subfloat[Uniform: $h=h_{\min}=h_\Gamma\approx0.0309$ ($8\,644$ cells).]{%
  \makebox[0.47\textwidth][c]{%
    \setlength{\fboxsep}{0.6pt}\begin{overpic}[width=0.33\textwidth]{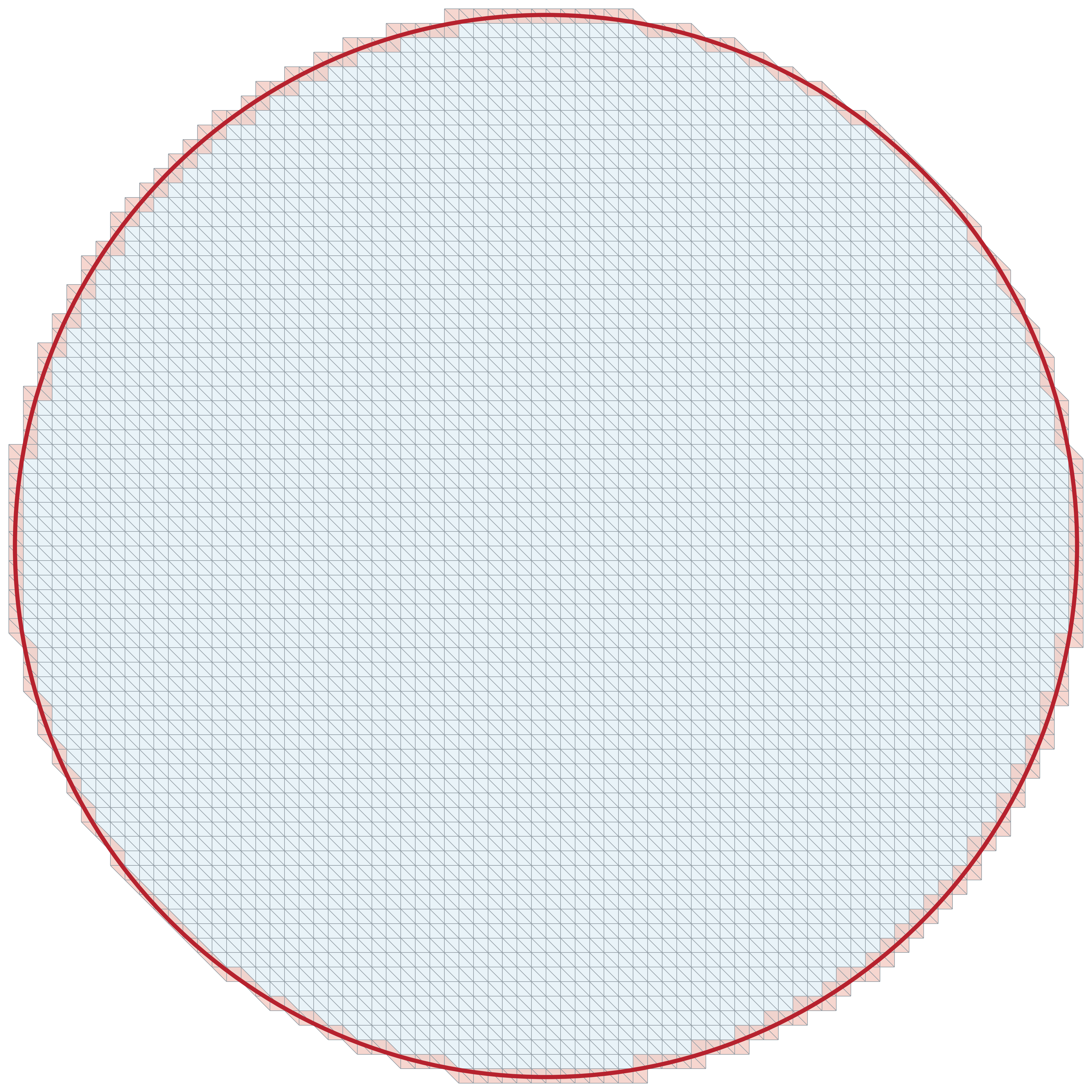}
      \put(68,0){\fcolorbox{black}{white}{\includegraphics[width=19mm]{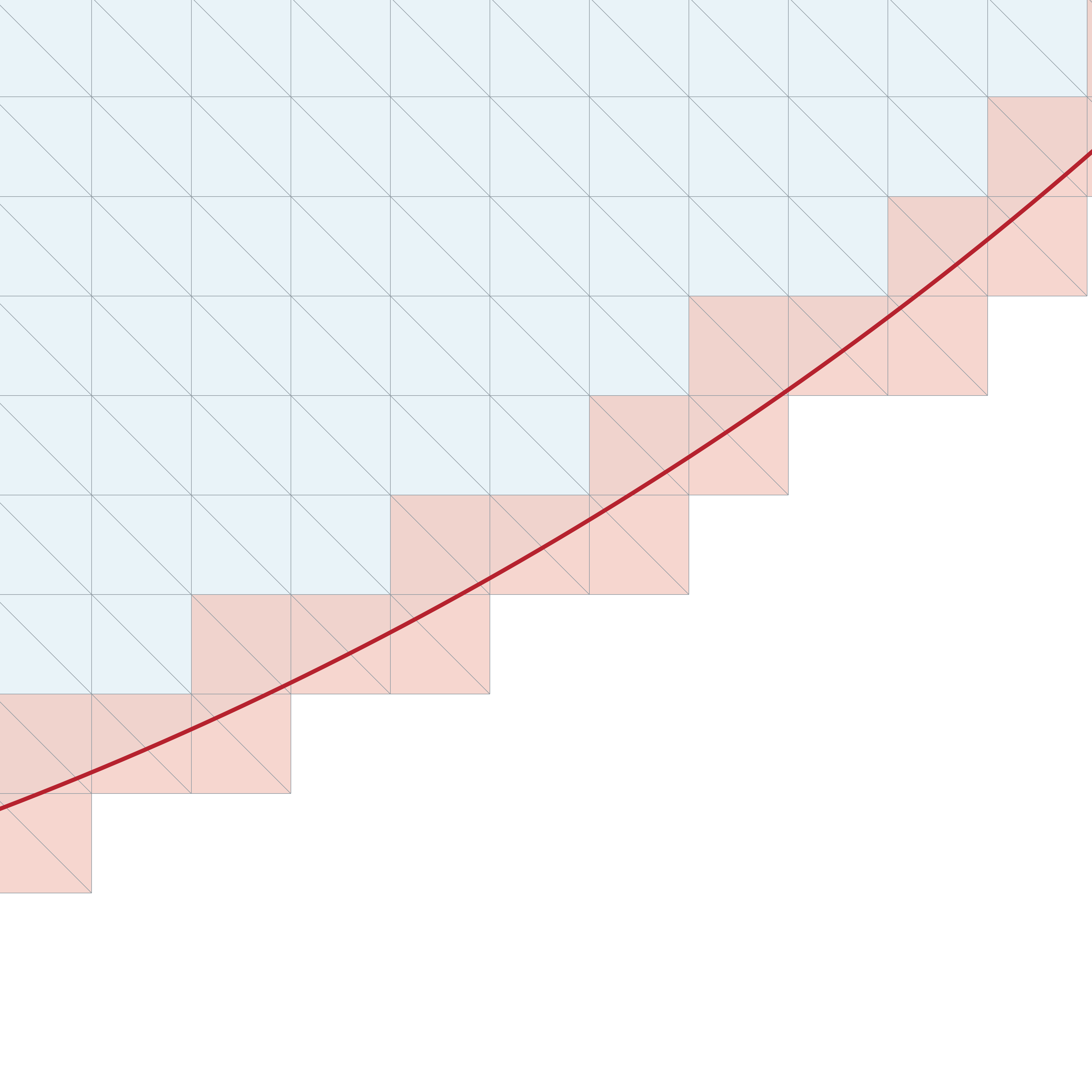}}}
    \end{overpic}\hspace*{5mm}%
  }%
}\hfill
\subfloat[Refined: $h\approx0.125$, $h_\Gamma\approx0.0183$, $h_{\min}\approx0.00850$ ($4\,027$ cells).]{%
  \makebox[0.47\textwidth][c]{%
    \setlength{\fboxsep}{0.6pt}\begin{overpic}[width=0.33\textwidth]{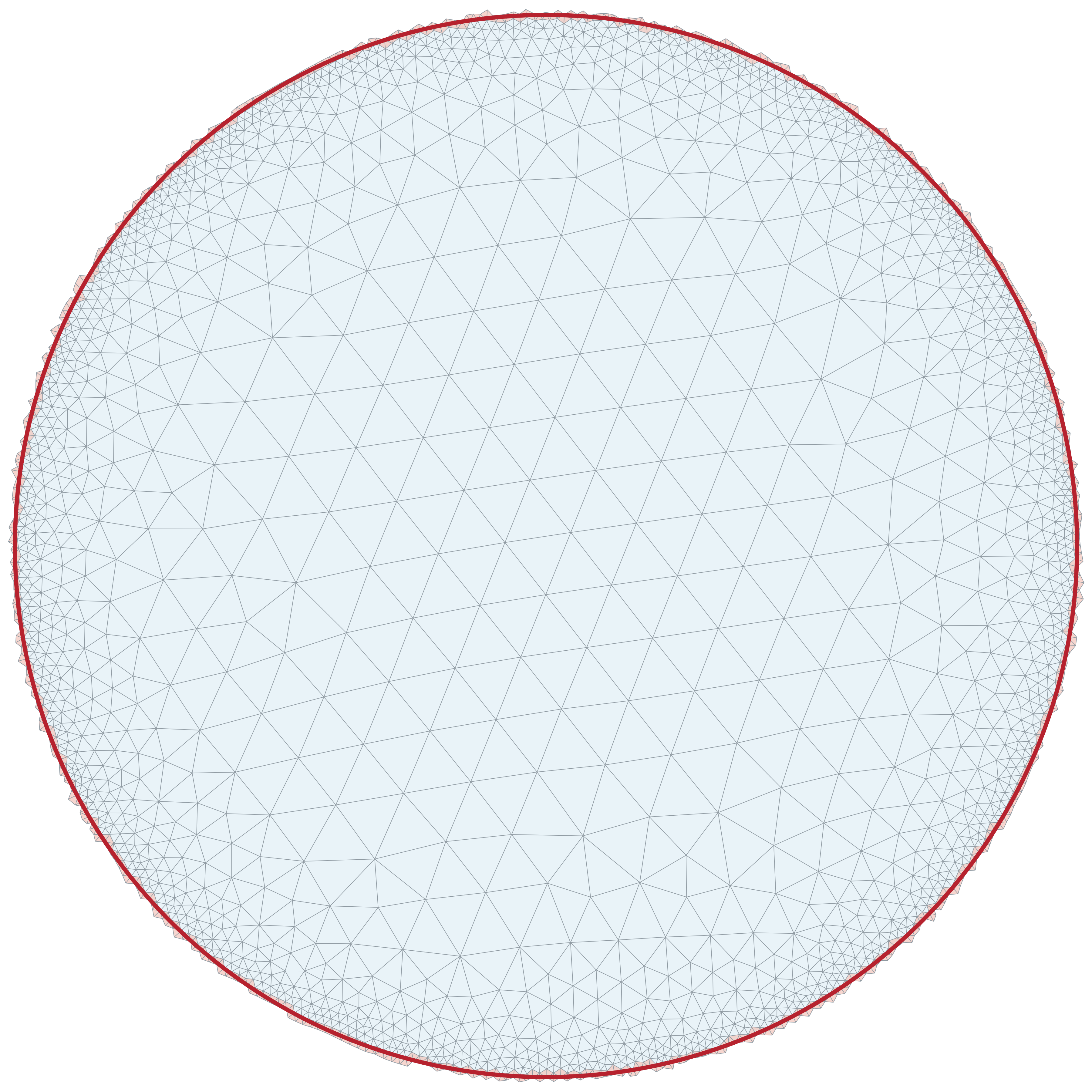}
      \put(68,0){\fcolorbox{black}{white}{\includegraphics[width=19mm]{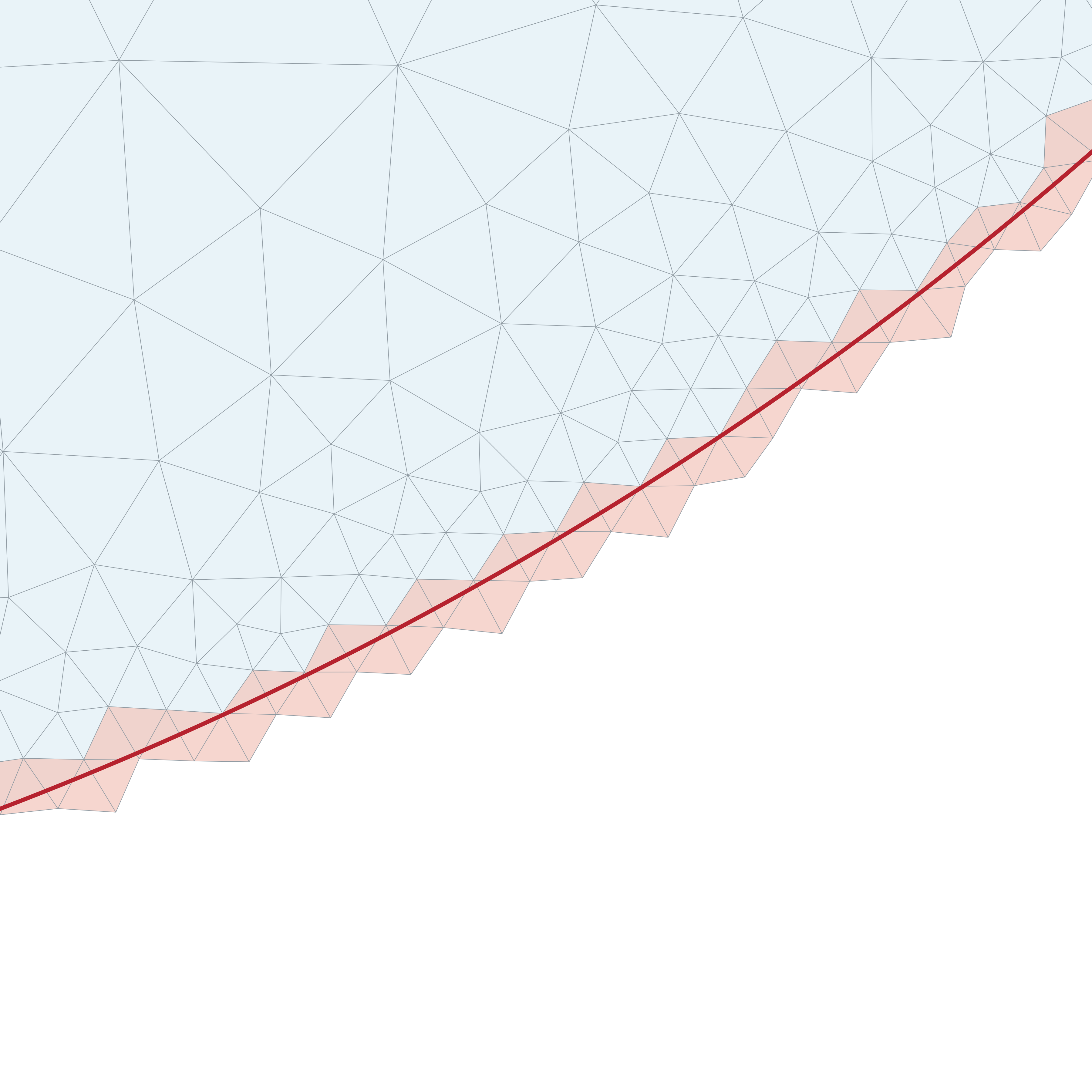}}}
    \end{overpic}\hspace*{5mm}%
  }%
}
\caption{Two-dimensional active meshes ($\Gamma$ in red; cut elements shaded).}
\label{fig:numerical-meshes}
\end{figure}

Figure~\ref{fig:numerical-meshes} displays the uniform background mesh and a mesh locally refined near~$\Gamma$ (motivated by Corollary~\ref{cor:boundary-refinement}(i)). Here patch stabilization uses $\rho=0.1p^2$ ($c_*=0.1$) and $\gamma_s=0.1$ for $p=1,\ldots,10$. On the uniform and locally refined meshes, $h_\Gamma/h_{\min}$ equals $1$ and approximately $2.15$, and $\max_{K\in\T_h^\Gamma}\max_{T\in\T_K^{\mathrm{patch}}}h_T/h_\Gamma$ equals $1$ and approximately $3.91$ (attained at $p=10$), respectively. With tubular radius $r_\Gamma=0.4$, all constructed patches satisfy $\omega_K\subset\Om_\Gamma$. At $p=10$, $(1+\rho)h_\Gamma/r_\Gamma$ reaches $0.851$ and $0.502$, $\rho h_\Gamma/h$ reaches $10$ and $1.46$, and patches average $21.8$ triangles (maximum $47$) and $12.4$ triangles (maximum $29$) on the two meshes.

\begin{figure}[!htbp]
\centering
\subfloat[$\kappa_{L^2}(A_h)$, 2D.]{\includegraphics[width=\numericalplotwidth]{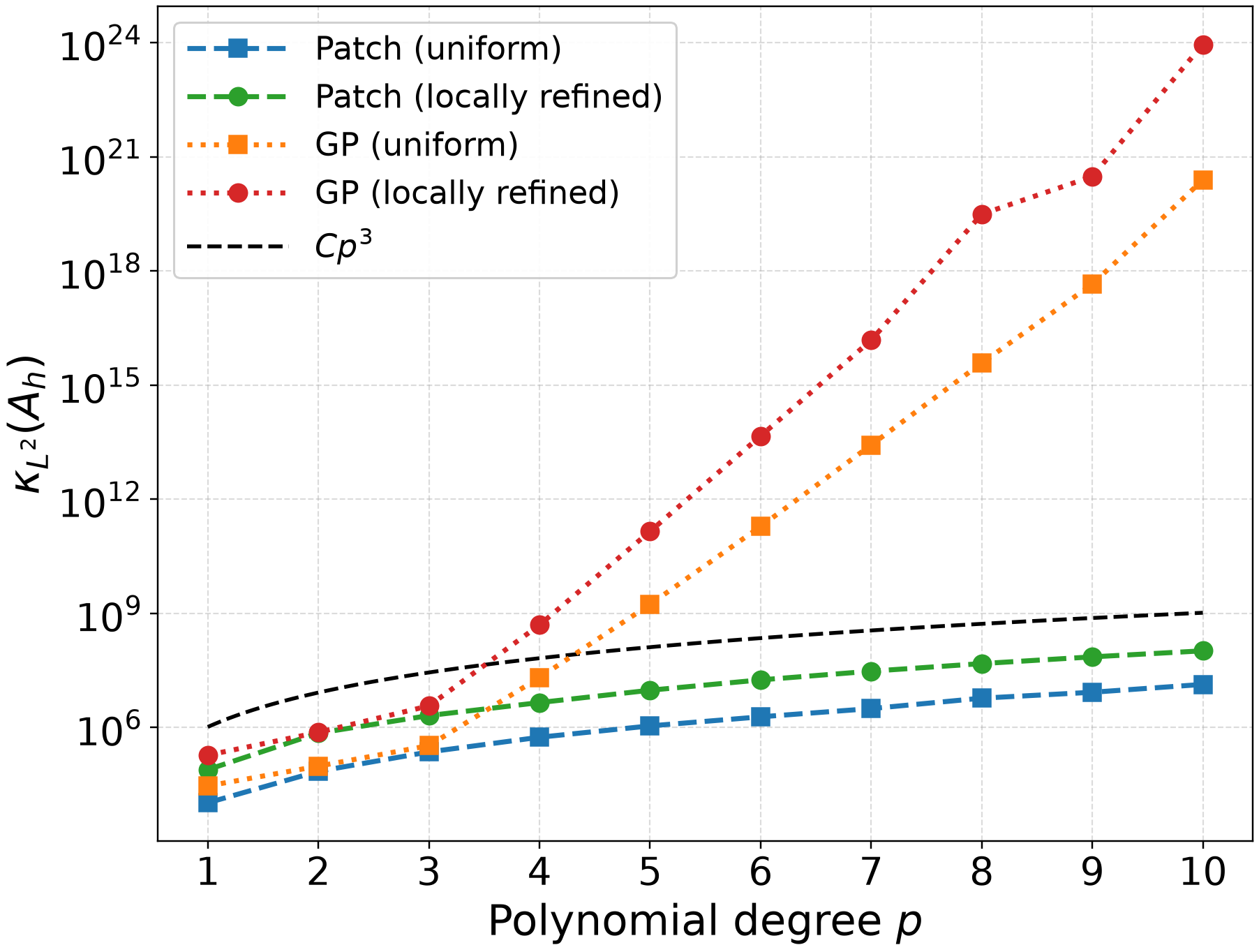}}\hspace{0.04\textwidth}%
\subfloat[$\kappa_2(A)$, 2D.]{\includegraphics[width=\numericalplotwidth]{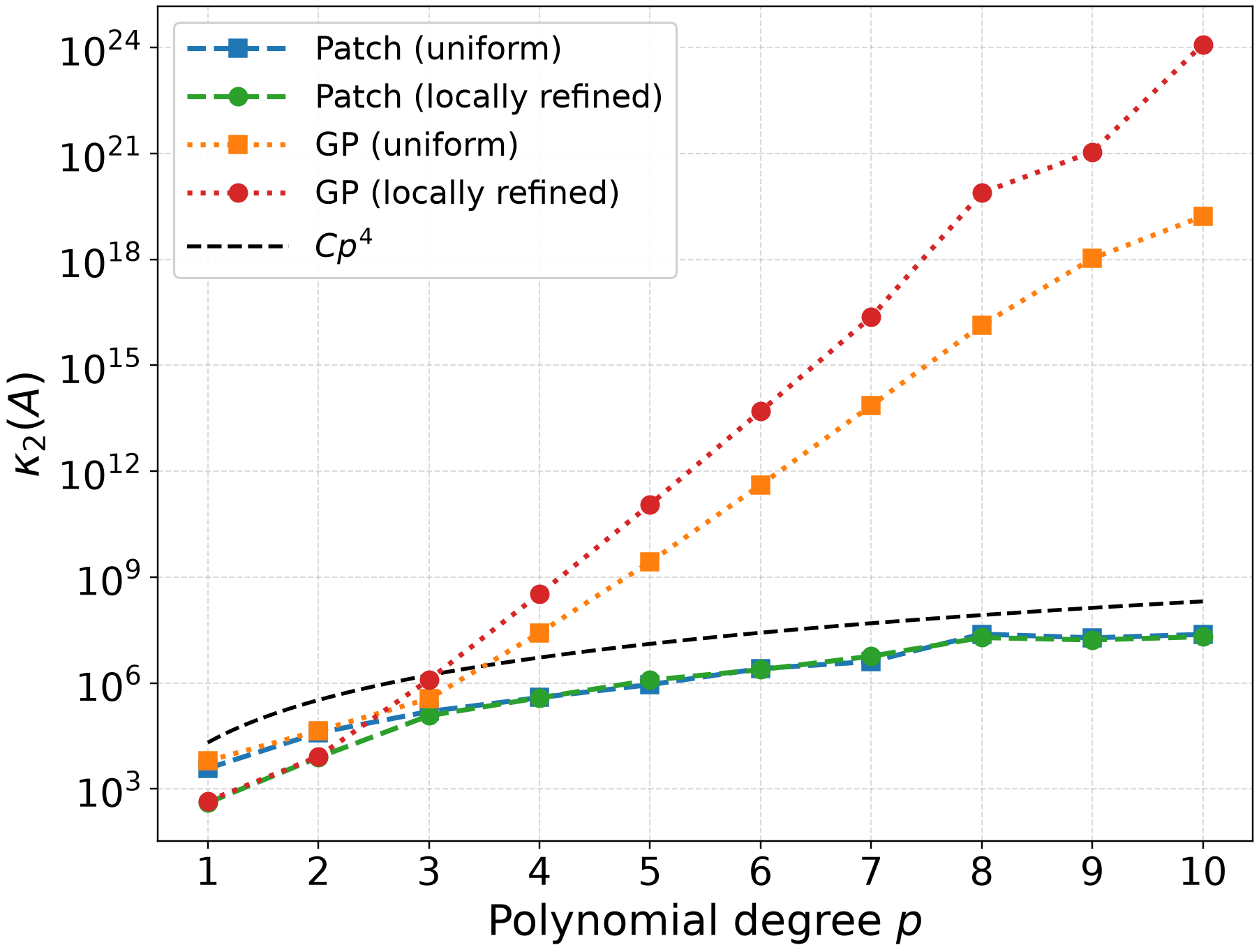}}
\caption{Condition numbers versus $p$ in 2D ($Cp^\alpha$ are reference slopes).}
\label{fig:numerical-conditioning}
\end{figure}

\begin{figure}[!htbp]
\centering
\subfloat[$\norm{u-u_h}_{L^2(\Om)}$, 2D.]{\includegraphics[width=\numericalplotwidth]{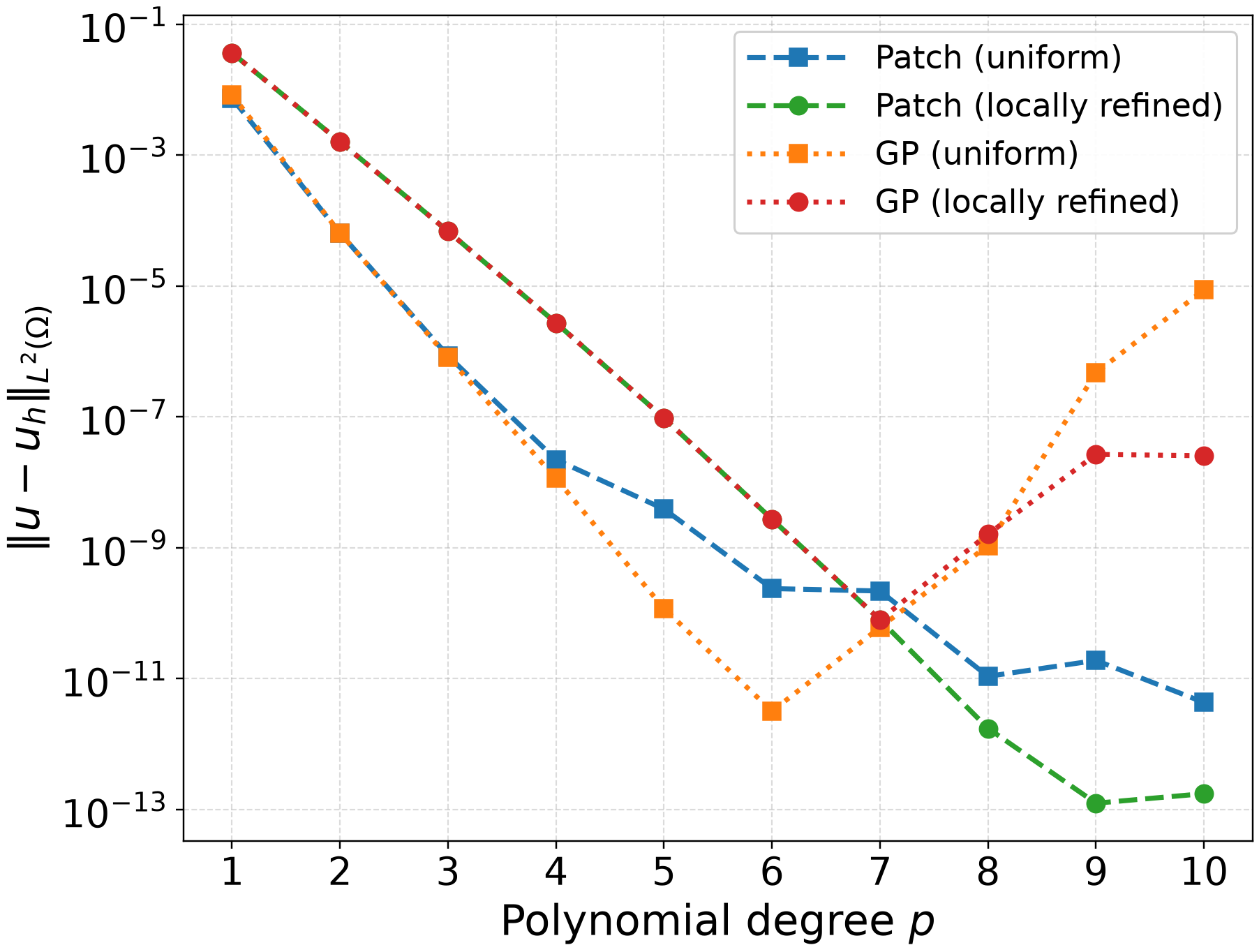}}\hspace{0.04\textwidth}%
\subfloat[$|u-u_h|_{H^1(\Om)}$, 2D.]{\includegraphics[width=\numericalplotwidth]{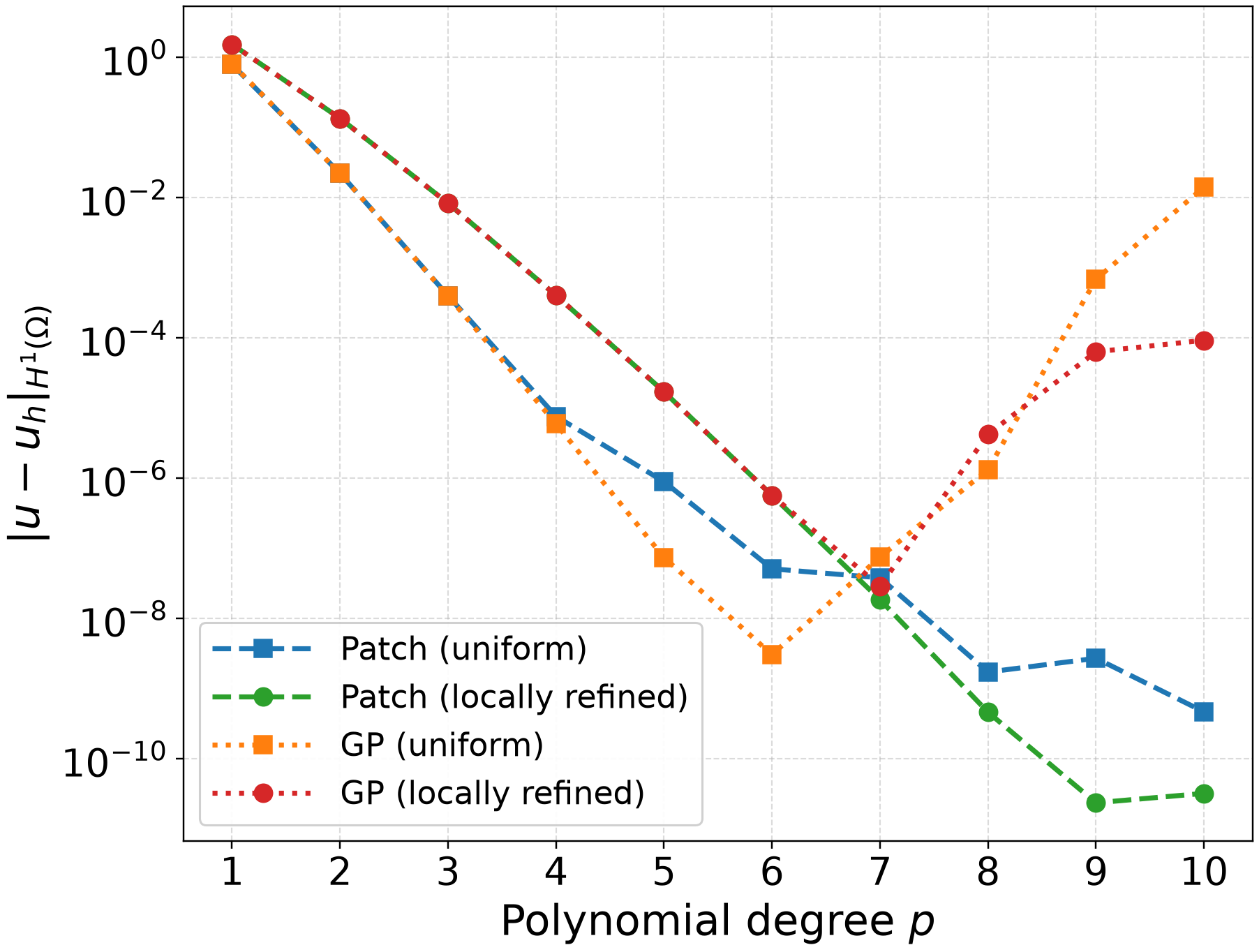}}
\caption{$L^2$-norm and $H^1$-seminorm errors versus $p$ in 2D.}
\label{fig:numerical-errors}
\end{figure}

Figure~\ref{fig:numerical-conditioning} shows substantially slower condition-number growth with patch stabilization than with standard ghost-penalty stabilization on both meshes. On the uniform mesh, $\kappa_{L^2}(A_h)$ and $\kappa_2(A)$ under patch stabilization grow roughly like $p^3$ and $p^4$, both well below the worst-case upper bounds of Theorems~\ref{lm:condition} and~\ref{thm:compatible-condition}. 
Correspondingly, in Figure~\ref{fig:numerical-errors}, the errors using standard ghost penalty (GP) deteriorate at large~$p$ under roundoff amplification, whereas the errors using patch stabilization (Patch) are much smaller on both meshes for $p\ge8$.

\begin{figure}[!htbp]
\centering
\subfloat[$\kappa_2(A)$ at $p=10$.]{\includegraphics[width=\numericalplotwidth]{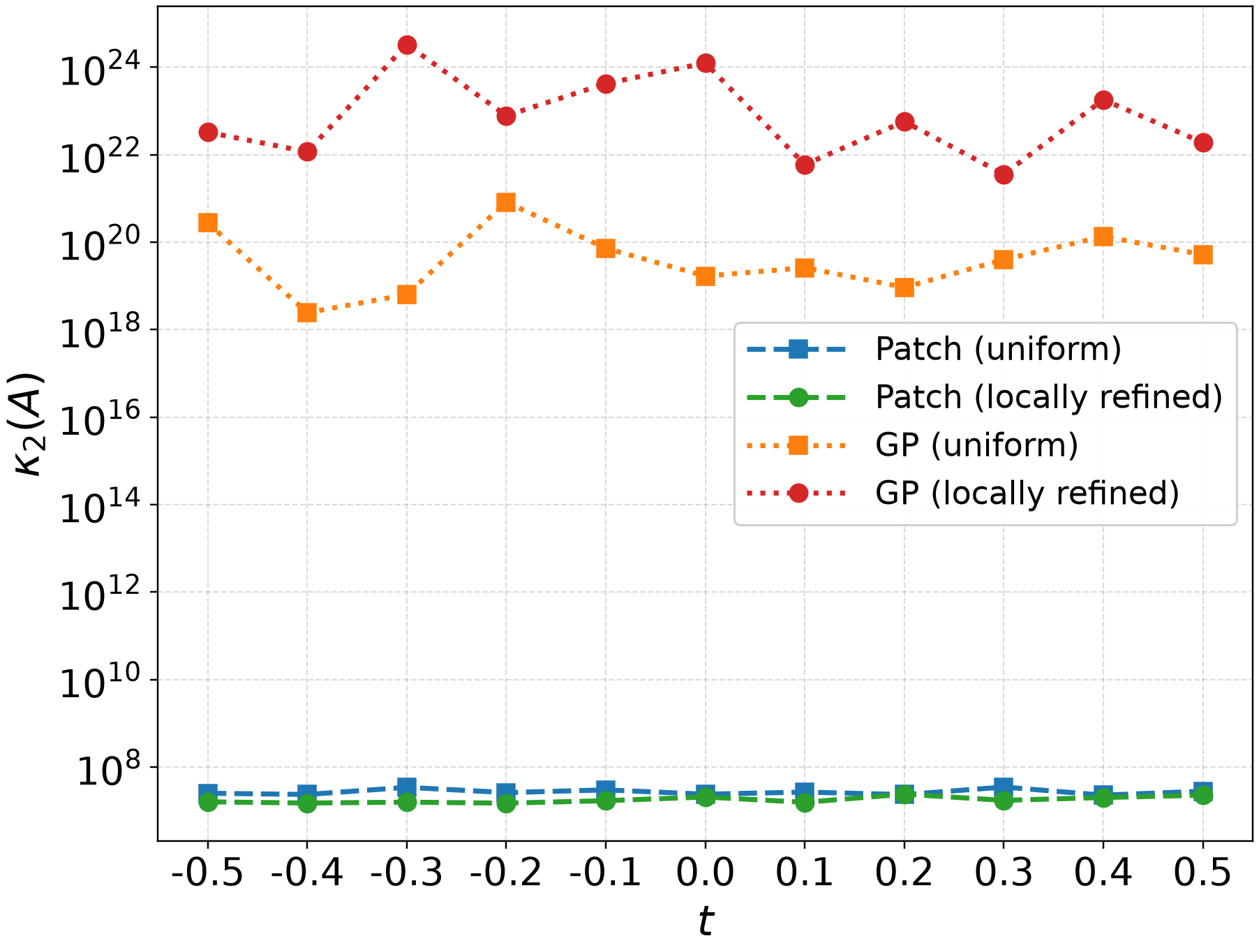}}\hspace{0.04\textwidth}%
\subfloat[$|u-u_h|_{H^1(\Om_t)}$ at $p=10$.]{\includegraphics[width=\numericalplotwidth]{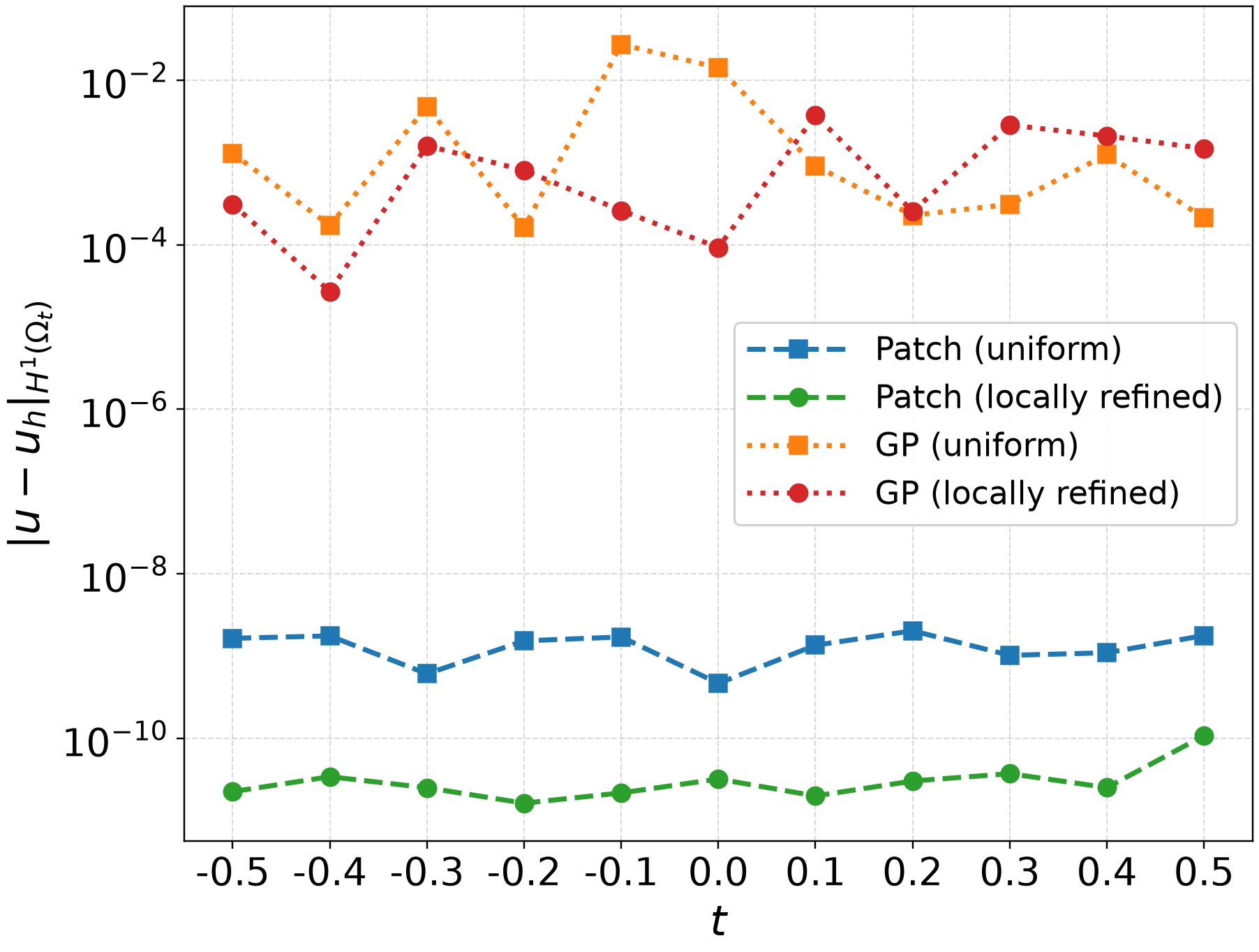}}
\caption{Cut-position sensitivity versus $t$ at $p=10$ in 2D.}
\label{fig:numerical-cut-position}
\end{figure}

To test cut-position robustness at $p=10$, we vary the disk radius over $\Om_t=\{\boldsymbol{x}\in\R^2:|\boldsymbol{x}|<0.8+0.04t\}$ for $t\in[-0.5,0.5]$, spanning more than one boundary cell width on both meshes. Figure~\ref{fig:numerical-cut-position} confirms that $\kappa_2(A)$ and $|u-u_h|_{H^1(\Om_t)}$ remain virtually flat under patch stabilization, whereas the results using standard ghost penalty exhibit visible fluctuations.

\begin{figure}[!htbp]
\centering
\includegraphics[width=\numericalplotwidth]{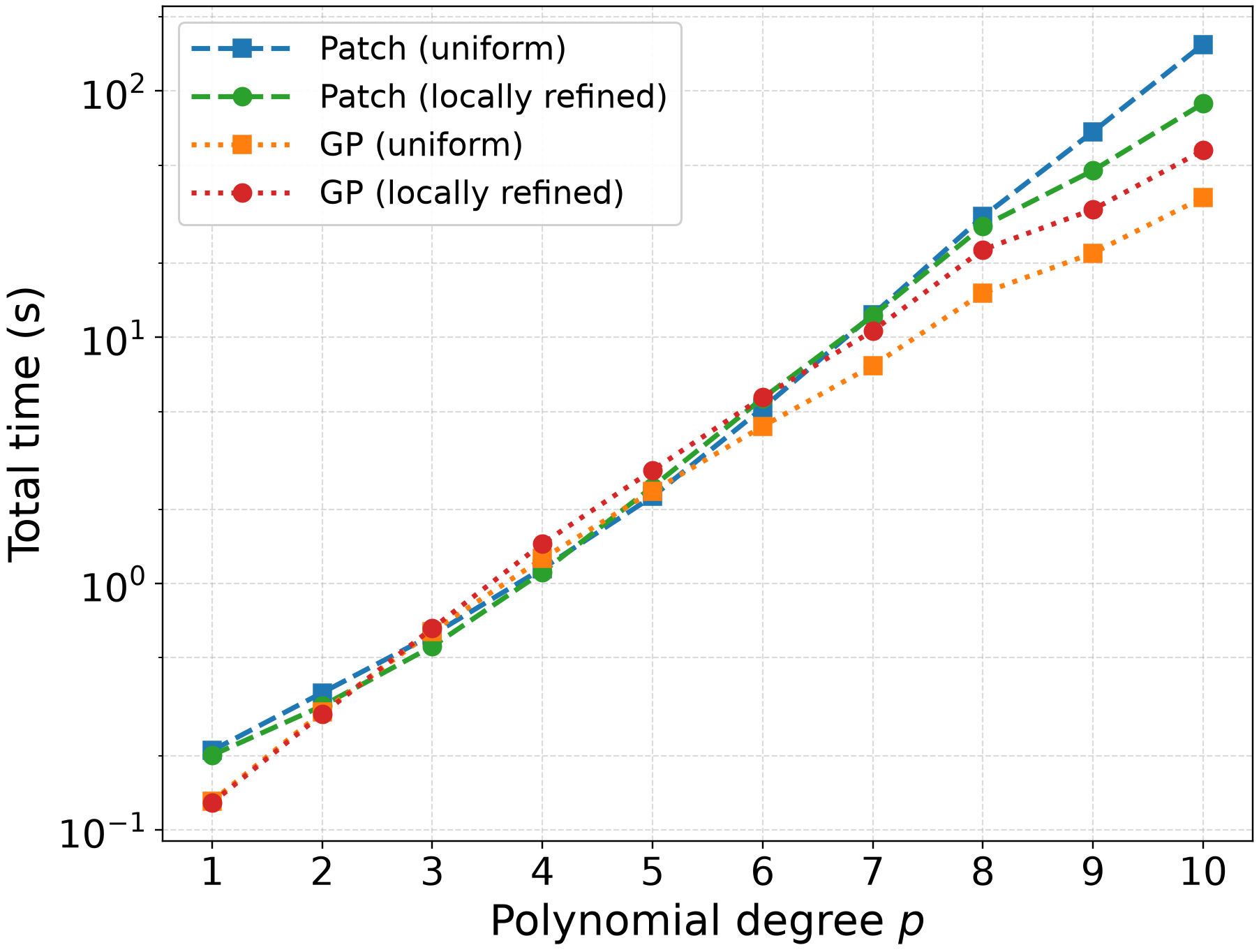}
\caption{Combined assembly and direct-solve time versus $p$ in 2D.}
\label{fig:numerical-performance}
\end{figure}

\begin{figure}[!htbp]
\centering
\subfloat[Cumulative CG iterations, 2D.]{\includegraphics[width=\numericalplotwidth]{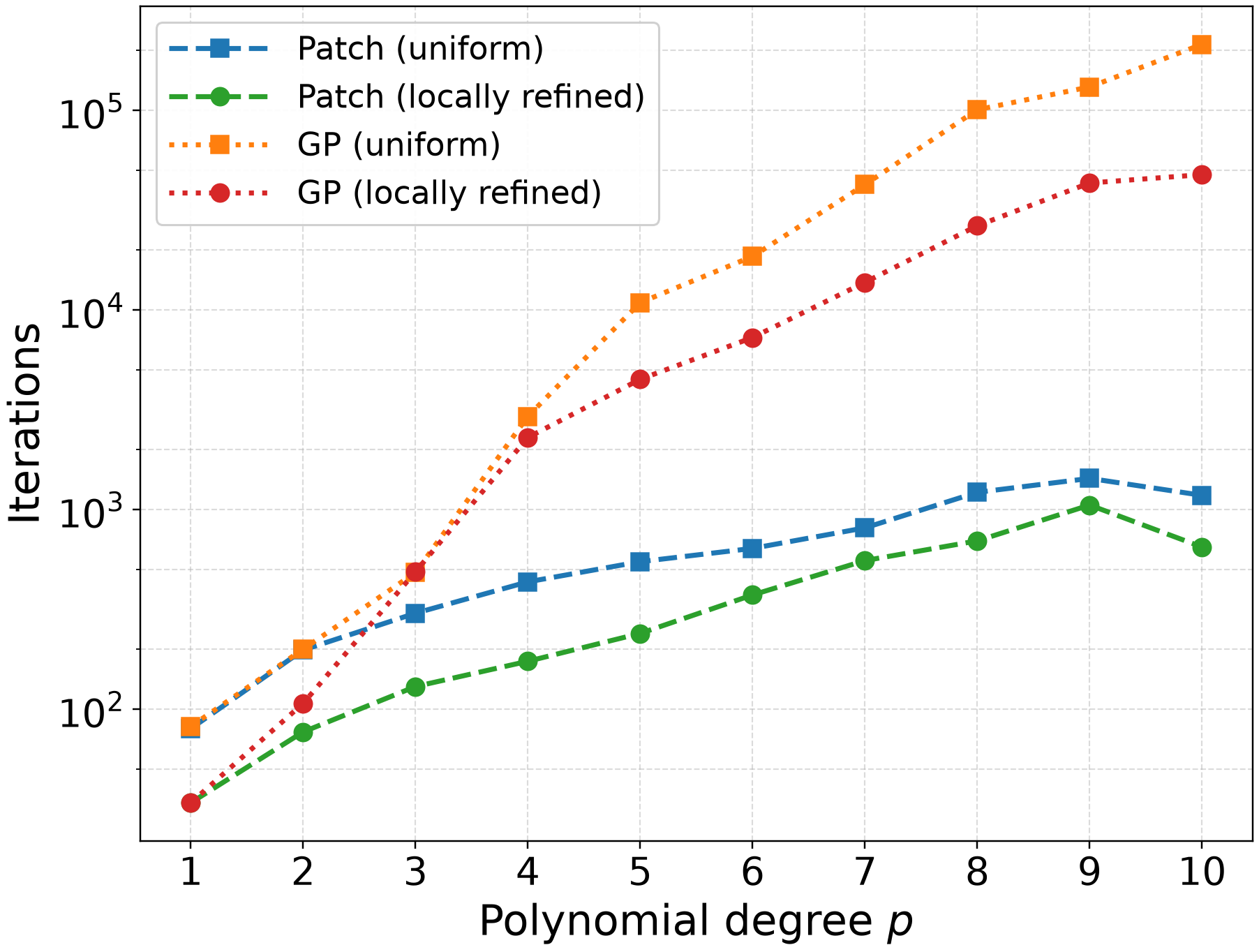}}\hspace{0.04\textwidth}%
\subfloat[Attained $|u-u_h|_{H^1(\Om)}$, 2D.]{\includegraphics[width=\numericalplotwidth]{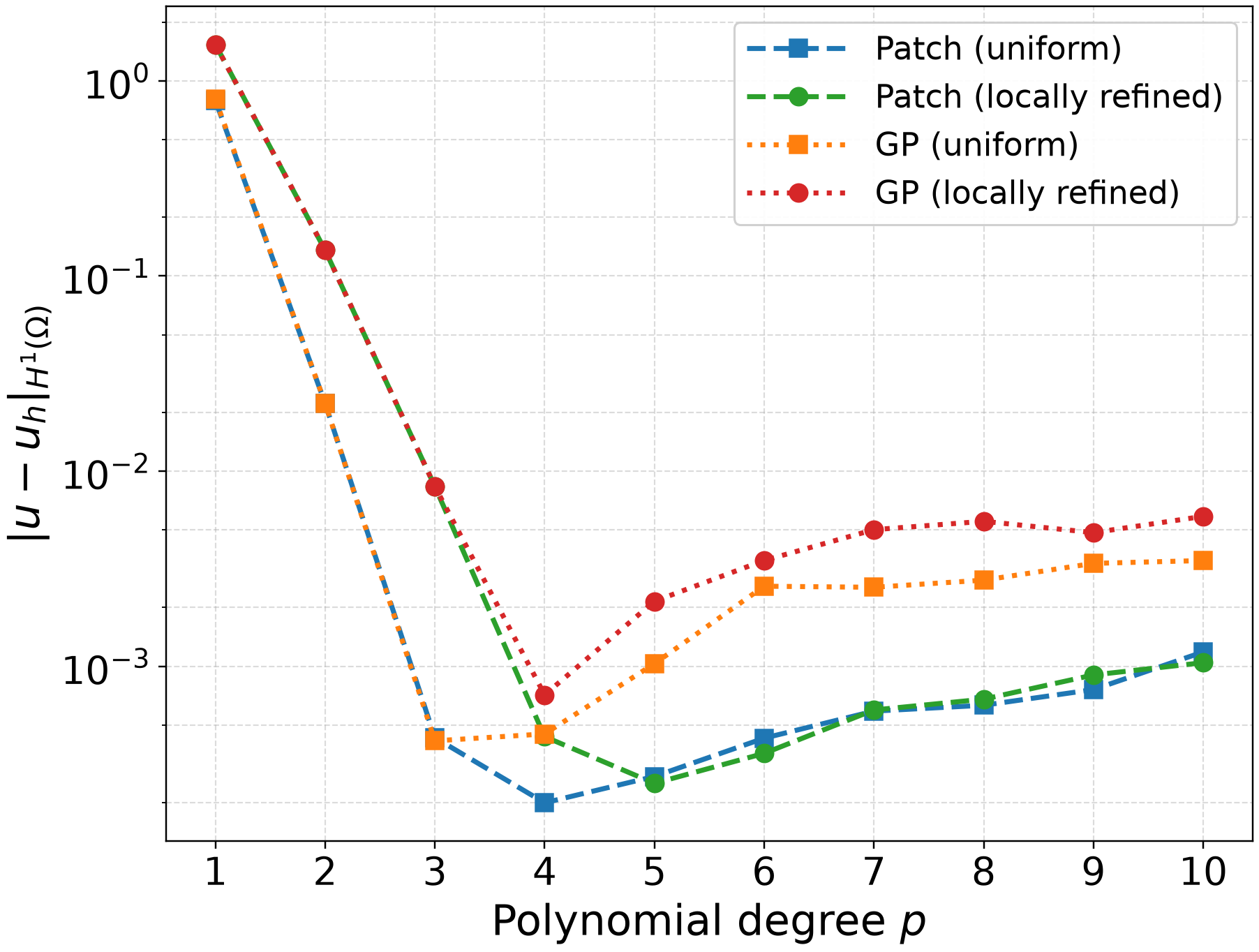}}
\caption{Preconditioned CG iterations and attained $H^1$-seminorm errors versus $p$ in 2D.}
\label{fig:numerical-iterative-performance}
\end{figure}

Figure~\ref{fig:numerical-performance} reports combined assembly and PARDISO direct-solve wall times. Patch stabilization is more expensive on the uniform mesh at high~$p$ because of larger patches and wider projection fill-in, whereas wall times for the two methods on the locally refined mesh remain comparable. Figure~\ref{fig:numerical-iterative-performance} reports conjugate gradient solves on eight MPI ranks (using the default deal.II shared-mesh partition), preconditioned by block Jacobi with one local SSOR sweep ($\omega=1$) per rank. Iteration counts are cumulative across any restarts triggered by explicit true-residual checks at $\enorm{\boldsymbol b-A\boldsymbol x_k}/\enorm{\boldsymbol b}\le10^{-7}$. At high degrees, patch stabilization requires far fewer iterations and attains smaller $H^1$-seminorm errors than standard ghost penalty on both meshes.

\FloatBarrier
\subsection{Three-dimensional experiments}\label{sec:numerics-3d}

\begin{figure}[!htbp]
\centering
\subfloat[$\kappa_{L^2}(A_h)$, 3D.]{\includegraphics[width=\numericalplotwidth]{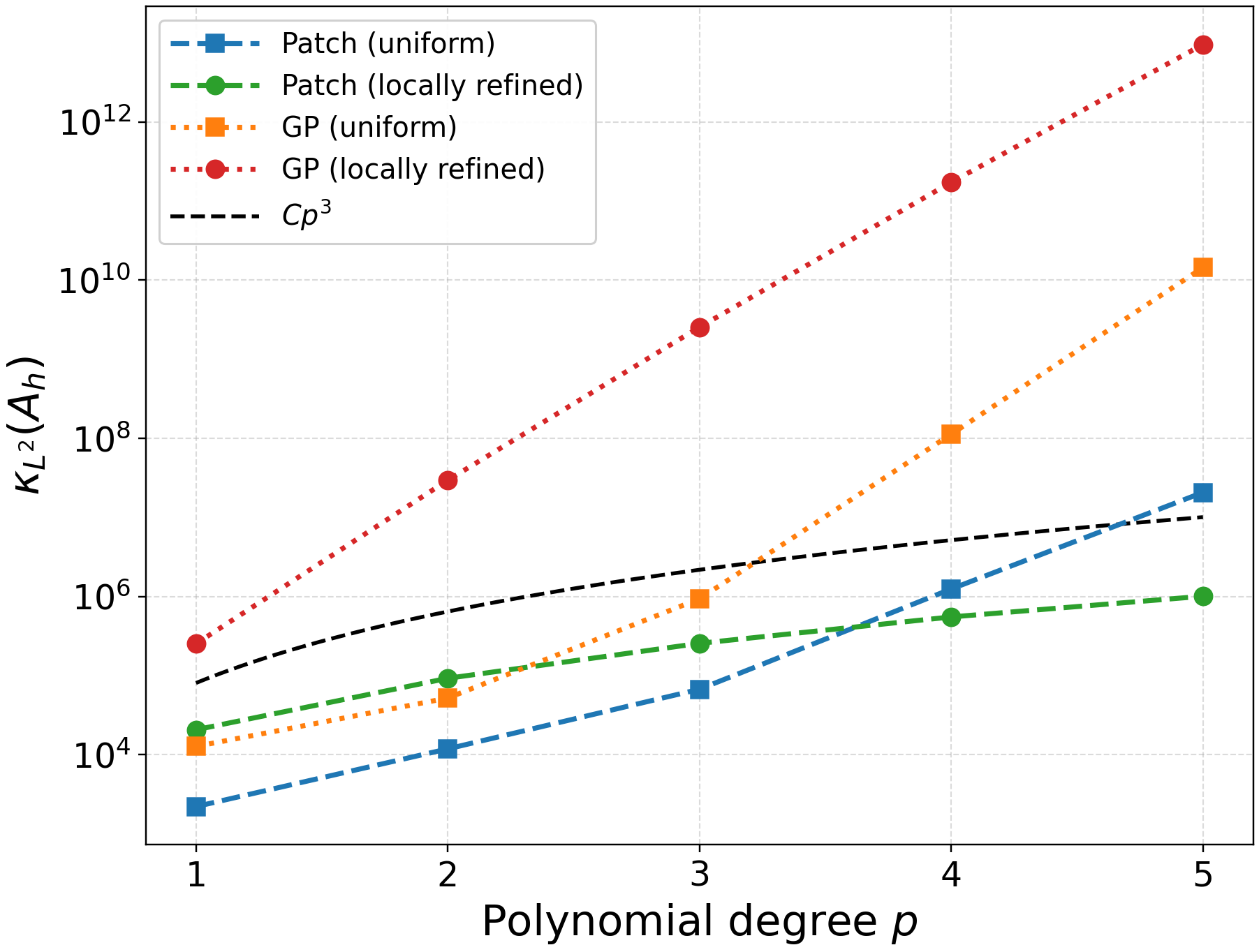}}\hspace{0.04\textwidth}%
\subfloat[$\kappa_2(A)$, 3D.]{\includegraphics[width=\numericalplotwidth]{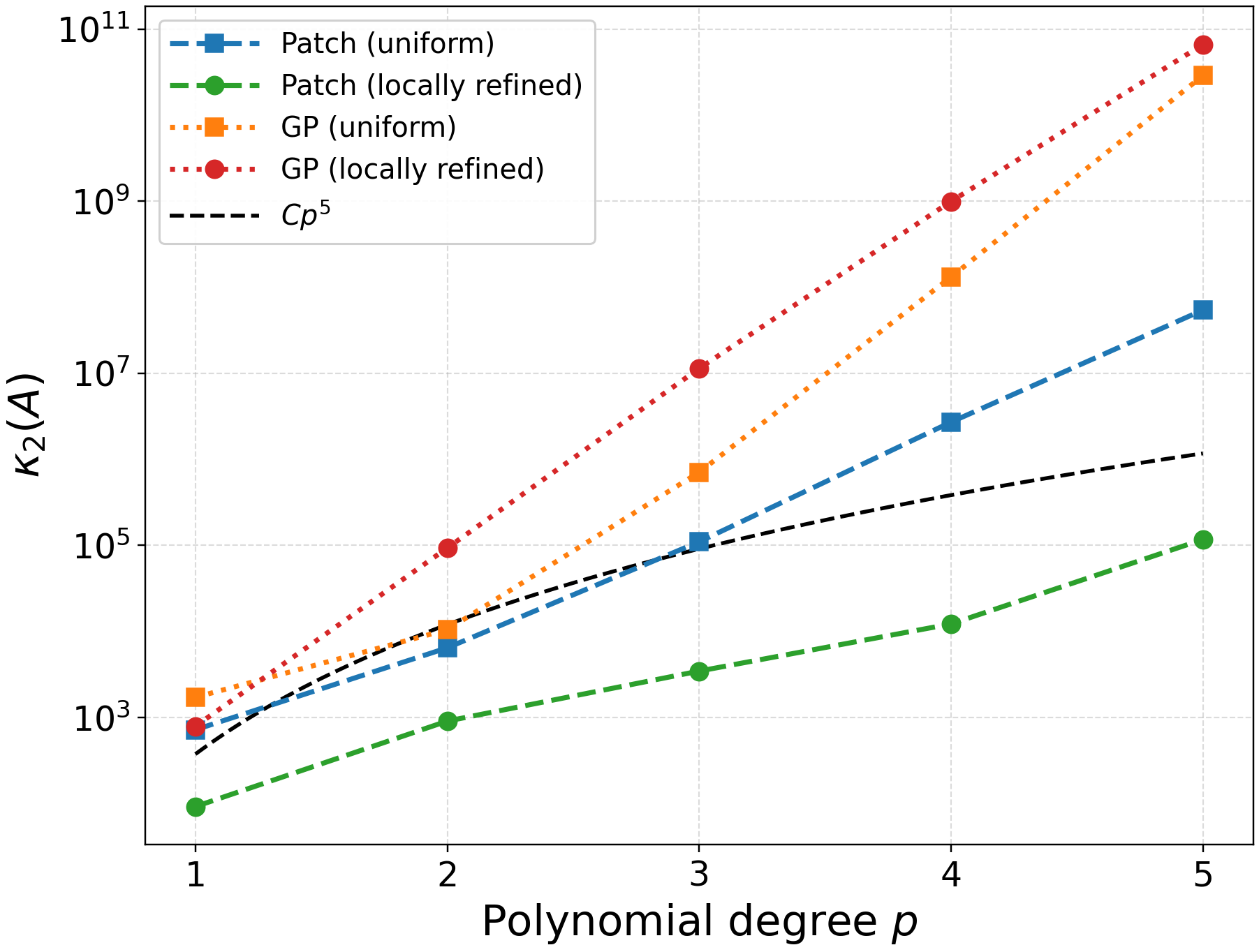}}
\caption{Condition number estimates versus $p$ in 3D ($Cp^3$ and $Cp^5$ are reference slopes).}
\label{fig:numerics-3d-conditioning}
\end{figure}

\begin{figure}[!htbp]
\centering
\subfloat[$\norm{u-u_h}_{L^2(\Om)}$, 3D.]{\includegraphics[width=\numericalplotwidth]{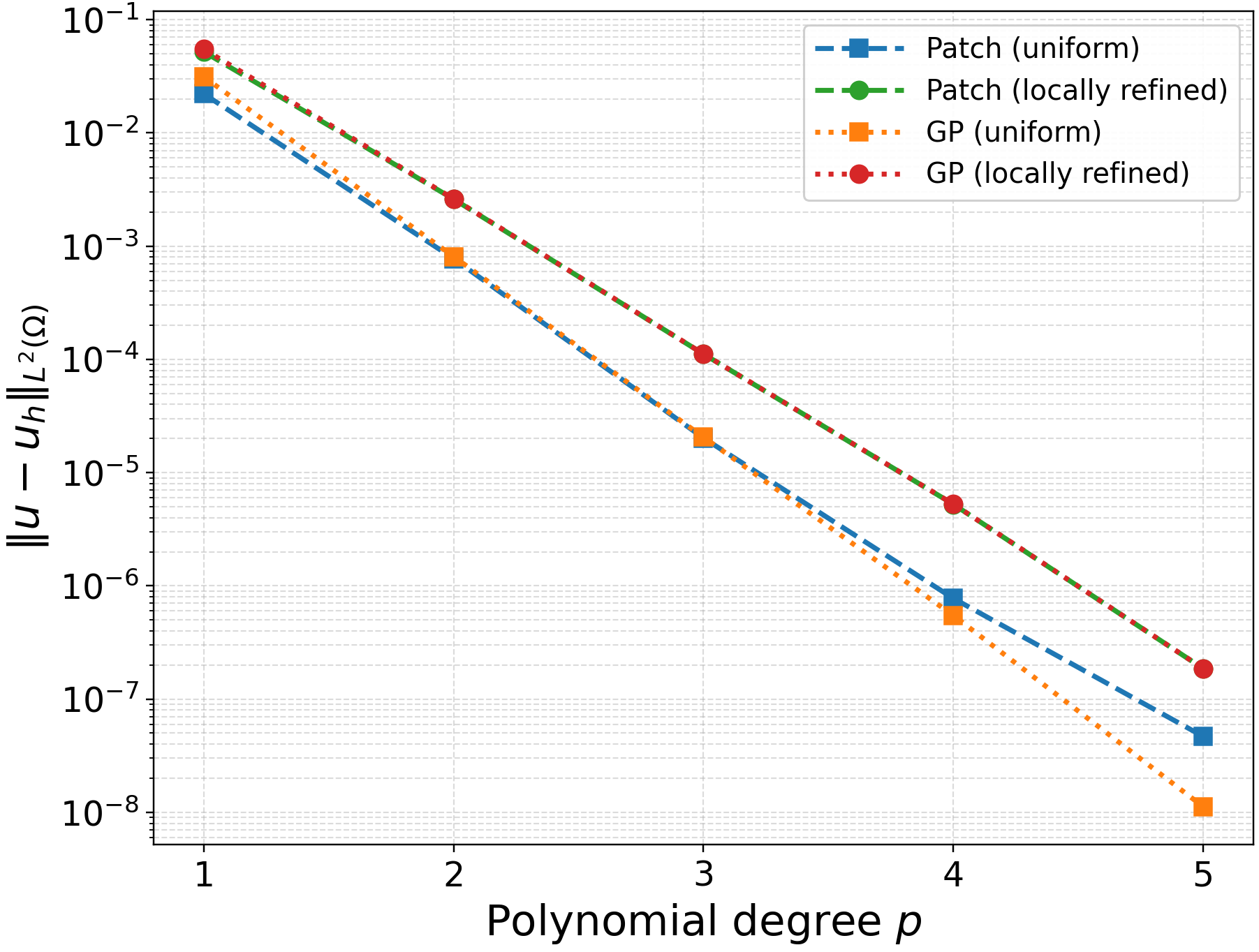}}\hspace{0.04\textwidth}%
\subfloat[$|u-u_h|_{H^1(\Om)}$, 3D.]{\includegraphics[width=\numericalplotwidth]{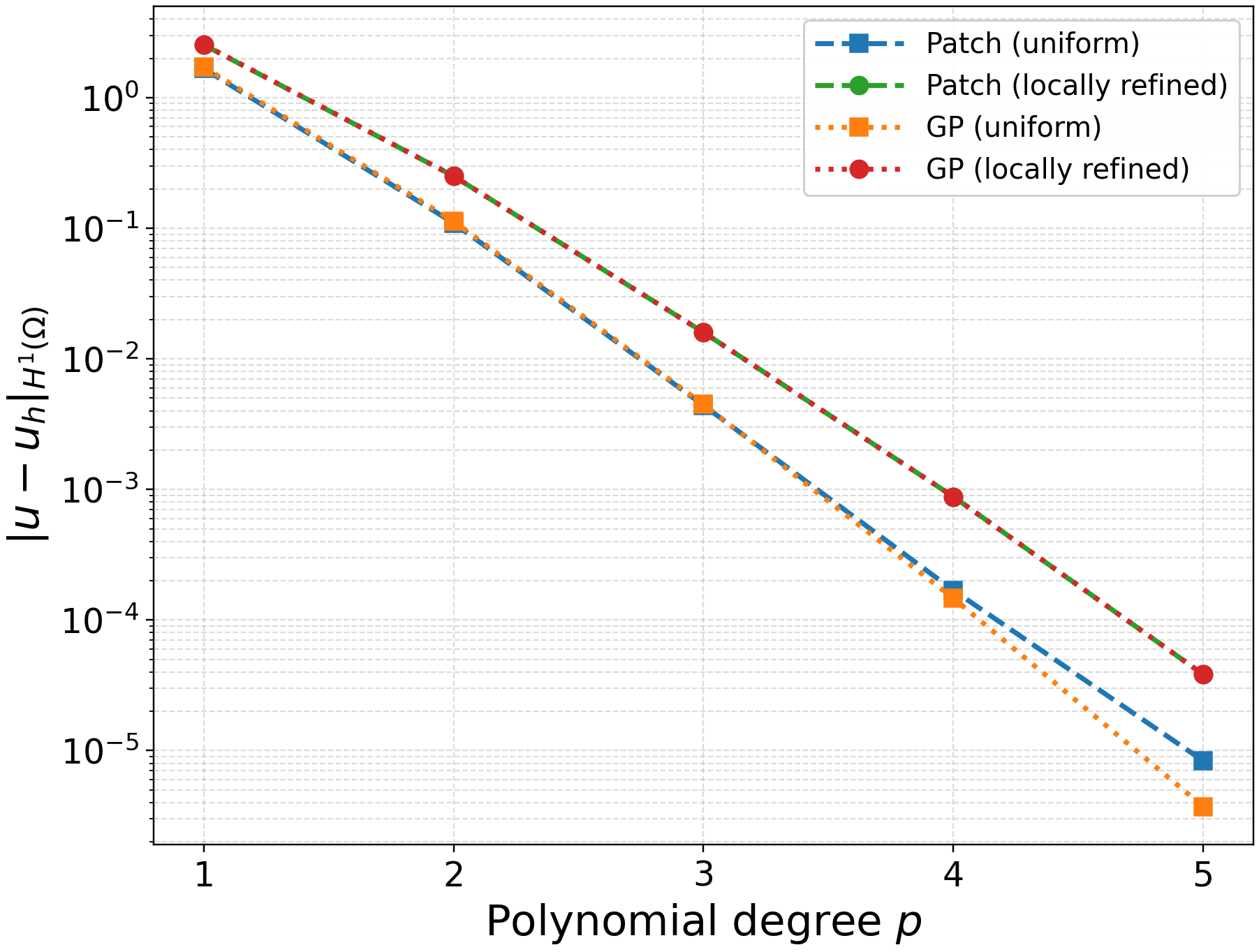}}
\caption{$L^2$-norm and $H^1$-seminorm errors versus $p$ in 3D.}
\label{fig:numerics-3d-errors}
\end{figure}

\begin{figure}[!htbp]
\centering
\includegraphics[width=\numericalplotwidth]{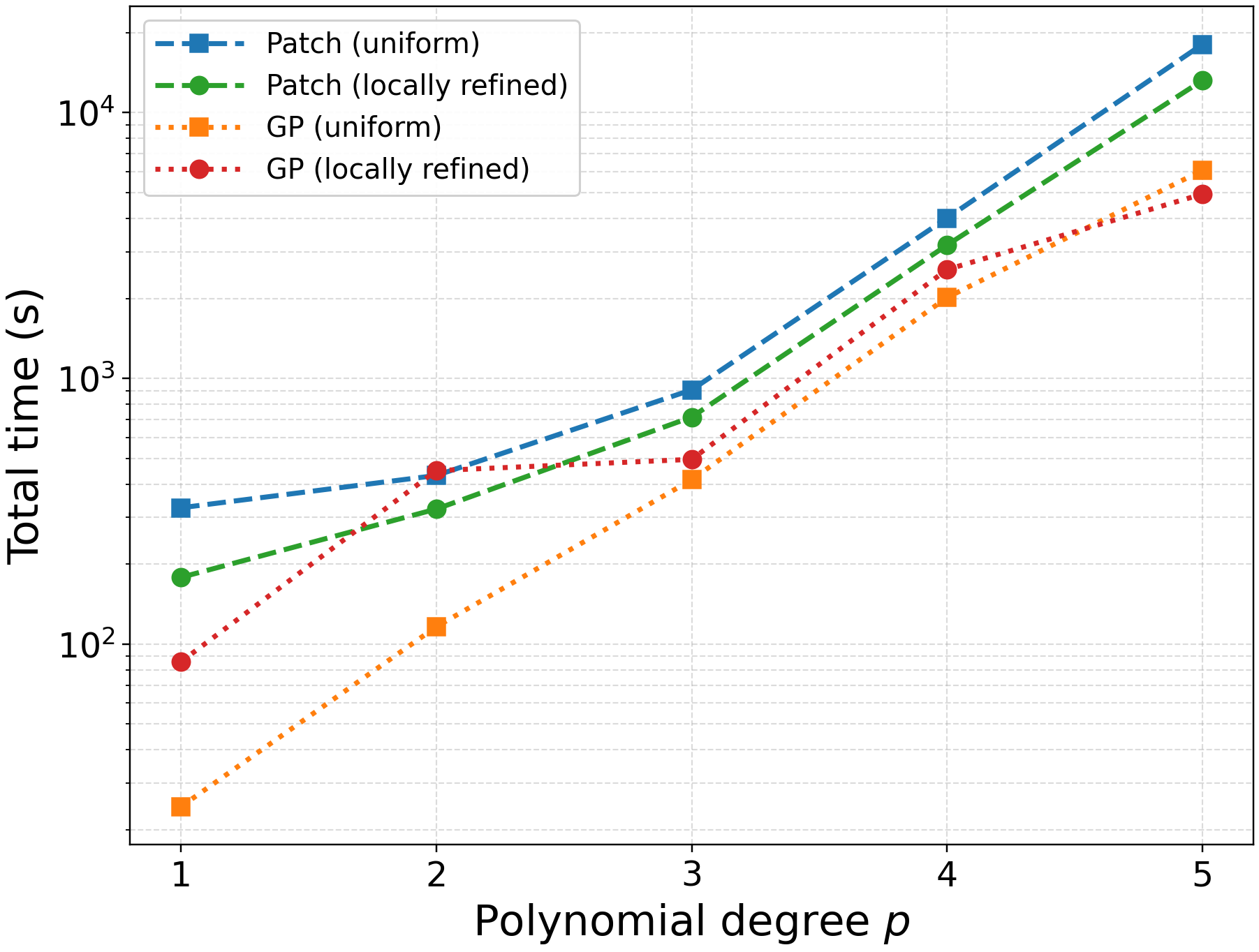}
\caption{Combined assembly and direct-solve time versus $p$ in 3D.}
\label{fig:numerics-3d-performance}
\end{figure}

We next test $p=1,\ldots,5$ on uniform and boundary-refined tetrahedral meshes (Table~\ref{tab:numerics-3d-meshes}), setting $\gamma_D=20$, $\rho=0.02p^2$, and $\gamma_s=0.03$ for patch stabilization. Figure~\ref{fig:numerics-3d-conditioning} shows consistently smaller condition numbers and slower growth with patch stabilization than with standard ghost penalty on both meshes. In Figure~\ref{fig:numerics-3d-errors}, both methods achieve spectral-like error decay, with nearly identical accuracy on the locally refined mesh and slightly smaller errors using standard ghost penalty on the uniform mesh at $p=4,5$. Figure~\ref{fig:numerics-3d-performance} shows that denser patch coupling increases the 3D direct-solve time for patch stabilization at $p=5$.

\begin{table}[!htbp]
\centering
\caption{Mesh statistics for the three-dimensional tetrahedral experiments.}
\label{tab:numerics-3d-meshes}
\begin{tabular}{lrrrr}
\toprule
Mesh & Active tetrahedra & Cut tetrahedra & $h_\Gamma$ & $h$ \\
\midrule
Uniform & $140\,696$ & $24\,152$ & $0.0619$ & $0.0619$ \\
Locally refined & $61\,725$ & $31\,200$ & $0.0463$ & $0.1296$ \\
\bottomrule
\end{tabular}
\end{table}

\FloatBarrier
\section{Conclusions}\label{sec:conclusions}

We have analyzed a degree-scaled patch-projection stabilization for high-order continuous CutFEM on simplicial meshes. Under the boundary resolution condition~\eqref{eq:patch-scales}, we proved cut-independent stability and $hp$-error estimates at the effective patch scale $H=\max\{h,\rho h_\Gamma\}$, so that $\rho h_\Gamma\lesssim h$ recovers the global mesh scale~$h$. We further established basis-independent $L^2$ operator condition-number bounds of order $p^4h_{\min}^{-2}$. By maximizing determinants in edge, face, and interior bubble spaces, we also constructed conforming Lagrange bases for every degree. In this basis, the unpreconditioned stiffness-matrix condition number satisfies a cut-independent bound scaling as $p^{d(d+1)}(1+\log p)$, namely $p^6(1+\log p)$ in two dimensions and $p^{12}(1+\log p)$ in three dimensions. Numerical experiments in two and three dimensions confirm substantially slower condition-number growth at high degrees compared with derivative-jump ghost-penalty stabilization, leading to improved finite-precision accuracy and faster preconditioned conjugate gradient convergence in two dimensions.

\section*{Acknowledgments}
The authors thank Professor Zhiming Chen for his constructive comments and helpful suggestions. The authors used Gemini and ChatGPT to check the errors in mathematical derivations, obtain suggestions for further improvements to the proofs and presentation, and assist with the implementation of the numerical algorithms.

\appendix
\section{A polynomial inverse inequality on the reference simplex}\label{app:reference-estimates}

Let $\lambda_j(\boldsymbol{x})=x_j$ ($1\le j\le d$) and $\lambda_{d+1}(\boldsymbol{x})=1-\sum_{j=1}^d x_j$ denote the barycentric coordinates on $\widehat K$.

\begin{lemma}[$H^1$--$L^\infty$ inverse inequality]\label{lem:polynomial-derivative}
Let $d=2,3$ and $p\ge1$. Every $q\in\PP_p(\widehat K)$ satisfies
\begin{equation}\label{eq:polynomial-derivative}
\norm{\nabla q}_{L^2(\widehat K)}^2
\lesssim p^2(1+\log p)\norm{q}_{L^\infty(\widehat K)}^2.
\end{equation}
\end{lemma}

\begin{proof}
Applying the simplex Bernstein inequality directly on~$\widehat K$ produces non-integrable factors $1/\lambda_j(\boldsymbol{x})$ near~$\partial\widehat K$; we therefore enlarge~$\widehat K$ slightly before differentiating. Set $\varepsilon=p^{-2}$ and $\widehat K_{\mathrm{ext}}:=\{\boldsymbol{x}\in\R^d:\lambda_j(\boldsymbol{x})\ge-\varepsilon,\ 1\le j\le d+1\}$. Since at most $d$ barycentric coordinates are negative on $\widehat K_{\mathrm{ext}}$, $\sum_{j=1}^{d+1}\lambda_j(\boldsymbol{x})=1$ implies $\sum_{j=1}^{d+1}|\lambda_j(\boldsymbol{x})|\le1+2d\varepsilon$. The barycentric Chebyshev growth bound \cite[Proposition~5.1]{BosMauWaldron2020}, together with $\operatorname{arcosh}(1+t)\le\sqrt{2t}$ ($t\ge0$) and $p^2\varepsilon=1$, yields
\[
\norm{q}_{L^\infty(\widehat K_{\mathrm{ext}})}
\le\cosh\bigl(p\operatorname{arcosh}(1+2d\varepsilon)\bigr)\norm{q}_{L^\infty(\widehat K)}
\lesssim\norm{q}_{L^\infty(\widehat K)}.
\]
Notice that $\widehat K_{\mathrm{ext}}$ is an affine dilation of~$\widehat K$ by factor $1+(d+1)\varepsilon$, with barycentric coordinates $\mu_j(\boldsymbol{x})=(\lambda_j(\boldsymbol{x})+\varepsilon)/[1+(d+1)\varepsilon]$ ($1\le j\le d+1$). Applying the simplex Bernstein inequality \cite[Theorem~3.4]{MilevRevesz2005} on~$\widehat K_{\mathrm{ext}}$ and affine derivative scaling gives, for $\boldsymbol{x}\in\widehat K$ and $1\le j\le d$,
\begin{align*}
|\partial_jq(\boldsymbol{x})|^2
&\le\frac{p^2}{(1+(d+1)\varepsilon)^2}\norm{q}_{L^\infty(\widehat K_{\mathrm{ext}})}^2
     \Bigl(\frac{1}{\mu_j(\boldsymbol{x})}+\frac{1}{\mu_{d+1}(\boldsymbol{x})}\Bigr)\\
&\le p^2\norm{q}_{L^\infty(\widehat K_{\mathrm{ext}})}^2
     \Bigl(\frac{1}{\lambda_j(\boldsymbol{x})+\varepsilon}
          +\frac{1}{\lambda_{d+1}(\boldsymbol{x})+\varepsilon}\Bigr).
\end{align*}
For each $1\le j\le d+1$ and $0<t<1$, the $(d-1)$-dimensional measure of the section $\{\boldsymbol{x}\in\widehat K:\lambda_j(\boldsymbol{x})=t\}$, divided by $|\nabla\lambda_j|$, equals $(1-t)^{d-1}/(d-1)!\le1$. Integrating over $\widehat K$ and summing over $1\le j\le d$ therefore gives
\[
\norm{\nabla q}_{L^2(\widehat K)}^2
\le 2dp^2\norm{q}_{L^\infty(\widehat K_{\mathrm{ext}})}^2\int_0^1\frac{\mathrm dt}{t+\varepsilon}
=2dp^2\log(1+p^2)\norm{q}_{L^\infty(\widehat K_{\mathrm{ext}})}^2,
\]
which combines with $\norm{q}_{L^\infty(\widehat K_{\mathrm{ext}})}\lesssim\norm{q}_{L^\infty(\widehat K)}$ to prove~\eqref{eq:polynomial-derivative}.
\end{proof}

\begin{remark}[Comparison and sharpness]\label{rem:polynomial-derivative-sharpness}
By $\norm{q}_{L^2(\widehat K)}\le\norm{q}_{L^\infty(\widehat K)}$, the $L^2$ inverse inequality $\norm{\nabla q}_{L^2(\widehat K)}\lesssim p^2\norm{q}_{L^2(\widehat K)}$ \cite{Schwab1998} gives only $p^4\norm{q}_{L^\infty(\widehat K)}^2$, whereas~\eqref{eq:polynomial-derivative} achieves the sharp factor $p^2(1+\log p)$. Indeed, taking $q(\boldsymbol{x})=T_p(2x_1-1)$ (where $T_p$ denotes the degree-$p$ Chebyshev polynomial of the first kind), for which $\norm{q}_{L^\infty(\widehat K)}=1$, integrating over $x_2,\ldots,x_d$, and substituting $t=2x_1-1$ gives
\[
\norm{\nabla q}_{L^2(\widehat K)}^2
\ge\frac{2^{2-d}}{(d-1)!}\int_{-1}^1|T_p'(t)|^2\,\mathrm dt
=\frac{2^{3-d}p^2}{(d-1)!}\sum_{k=1}^p\frac{1}{2k-1}
\gtrsim p^2(1+\log p).
\]
\end{remark}

\section{\texorpdfstring{Proof of Lemma~\ref{lem:compatible-reference}}{Proof of compatible nodal estimates}}\label{app:compatible-nodal-proof}

\begin{proof}
We first build an $L^\infty$-bounded extension operator lifting continuous piecewise-$\PP_p$ boundary values from $\partial T$ to $\PP_p(T)$, and then map~$T$ to the unit sphere~$S^r$ to establish a weighted discrete sampling bound yielding~\eqref{eq:compatible-sampling}. Combining these two ingredients with an induction on the simplex dimension~$r$ gives the nodal inverse bound~\eqref{eq:compatible-inverse}, from which~\eqref{eq:compatible-energy} follows via Lemma~\ref{lem:polynomial-derivative}.

\emph{Step~1: Polynomial extension from the boundary.}\enspace
Let $T=\operatorname{conv}\{v_0,\ldots,v_r\}$ be the reference $r$-simplex for $r\in\{2,3\}$, with vertices $v_0=0$ and $v_j=e_j$ ($1\le j\le r$), index set $I=\{0,\ldots,r\}$, and barycentric coordinates $\lambda_0,\ldots,\lambda_r$. For $\varnothing\ne S\subseteq I$, set $F_S=\operatorname{conv}\{v_i:i\in S\}$ and $s_S(x)=\sum_{i\in S}\lambda_i(x)$. For $g\in\PP_p(F_S)$ ($p\ge1$), define the homogeneous extension
\[
(E_Sg)(x):=s_S(x)^p\,g\Bigl(\sum_{i\in S}\frac{\lambda_i(x)}{s_S(x)}v_i\Bigr)\quad(s_S(x)>0).
\]
Writing~$g$ in the barycentric coordinates $\{\lambda_i/s_S\}_{i\in S}$ of~$F_S$ as a homogeneous degree-$p$ polynomial shows that $E_Sg$ extends polynomially across $s_S=0$. Because $0\le s_S\le1$ on~$T$, it satisfies $E_Sg\in\PP_p(T)$, $(E_Sg)|_{F_S}=g$, and $\norm{E_Sg}_{L^\infty(T)}\le\norm{g}_{L^\infty(F_S)}$ (with $E_Ig=g$). For continuous piecewise-$\PP_p$ boundary data~$g$ on $\partial T$, we combine the face extensions by inclusion--exclusion:
\[
E_{\partial T}g:=\sum_{\varnothing\ne S\subsetneq I}(-1)^{r-|S|}E_S(g|_{F_S}),
\]
abbreviating $E_S(g|_{F_S})$ to $E_Sg$ and $E_{\partial T}(q|_{\partial T})$ to $E_{\partial T}q$. On any facet $F_{I\setminus\{k\}}$ (where $\lambda_k=0$), $s_{S\cup\{k\}}=s_S$ for every nonempty $S\subsetneq I\setminus\{k\}$, so the terms for $S$ and $S\cup\{k\}$ have opposite signs and cancel pairwise. Moreover, $E_{\{k\}}g=\lambda_k^pg(v_k)$ vanishes on $F_{I\setminus\{k\}}$ since $p\ge1$, and only $S=I\setminus\{k\}$ survives, giving
\begin{equation}\label{eq:compatible-extension}
(E_{\partial T}g)|_{\partial T}=g,\qquad
\norm{E_{\partial T}g}_{L^\infty(T)}\le(2^{r+1}-2)\norm{g}_{L^\infty(\partial T)}.
\end{equation}

\emph{Step~2: Weighted discrete sampling estimate.}\enspace
With $w_T:=2\prod_{j=0}^r\lambda_j^{-1/2}$ and $\mathcal X_p(T)$ denoting the compatible nodal set of Definition~\ref{def:compatible-nodes} on~$T$, we prove
\begin{equation}\label{eq:shared-sampling}
\sum_{x\in\mathcal X_p(T)}|q(x)|^s
\lesssim p^r\int_T|q|^sw_T\,\mathrm dx,
\qquad q\in\PP_p(T),\quad p\ge1,\quad s=1,2.
\end{equation}
Using the sphere map $\pi(x):=(\sqrt{\lambda_0(x)},\ldots,\sqrt{\lambda_r(x)})\in S^r_+$ with inverse $\pi^{-1}(y)=(y_1^2,\ldots,y_r^2)$ on the nonnegative orthant $S^r_+$ of $S^r=\{y\in\R^{r+1}:|y|_2=1\}$ \cite[Eqs.~(11.1.4), (13.1.3)]{DaiXu2013}, define $\widetilde q(y):=q(y_1^2,\ldots,y_r^2)$ on $S^r$, of degree at most $2p$. Then $\norm{\widetilde q}_{L^\infty(S^r)}=\norm{q}_{L^\infty(T)}$ and, by evenness in each coordinate and the Jacobian $\mathrm dS(y)=2^{-(r+1)}w_T(x)\,\mathrm dx$ of $y=\pi(x)$,
\[
\norm{\widetilde q}_{L^s(S^r)}^s
=2^{r+1}\int_{S_+^r}|\widetilde q(y)|^s\,\mathrm dS(y)
=\int_T|q(x)|^sw_T(x)\,\mathrm dx,\qquad s=1,2.
\]

Write $\mathcal X_p(T)=\{z_i\}$. We next check that the lifted nodes $\{\pi(z_i)\}$ are separated on~$S^r$ by geodesic distance $\operatorname{dist}_{S^r}(\pi(z_i),\pi(z_j))\ge(2p)^{-1}$ for $i\ne j$. For each node~$z_i$, let $S_i:=\{k\in I:\lambda_k(z_i)>0\}$ index its carrier face $F:=F_{S_i}$, let $\beta_{F,i}\in B_p(F)$ be the bubble cardinal polynomial of~\eqref{eq:bubble-cardinal} centered at~$z_i$ (taking $\beta_{F,i}\equiv1$ if $|S_i|=1$), and set $\widetilde\beta_i(y):=(E_{S_i}\beta_{F,i})(y_1^2,\ldots,y_r^2)$ on $S^r$, so that $\norm{\widetilde\beta_i}_{L^\infty(S^r)}\le1$ by~\eqref{eq:bubble-cardinal}. For $i\ne j$, assume without loss of generality that $|S_i|\ge|S_j|$. If $S_i=S_j$, then $z_j\in\operatorname{int}F$ with $z_j\ne z_i$, so $\beta_{F,i}(z_j)=0$. If $S_i\ne S_j$, then some $k\in S_i\setminus S_j$ satisfies $\lambda_k(z_j)=0$, so the homogeneous extension $E_{S_i}\beta_{F,i}$ vanishes at~$z_j$. In either case, $\widetilde\beta_i(\pi(z_i))=1$ and $\widetilde\beta_i(\pi(z_j))=0$. Along a constant-speed shortest geodesic arc $\gamma_{ij}:[0,1]\to S^r$ from $\pi(z_i)$ to $\pi(z_j)$, $\widetilde\beta_i$ restricts to a trigonometric polynomial of degree at most~$2p$, so the univariate Bernstein inequality gives
\[
1\le\int_0^1\Bigl|\frac{\mathrm d}{\mathrm dt}\widetilde\beta_i(\gamma_{ij}(t))\Bigr|\,\mathrm dt
\le 2p\,\operatorname{dist}_{S^r}(\pi(z_i),\pi(z_j)).
\]
Hence the spherical caps $B_i:=\{y\in S^r:\operatorname{dist}_{S^r}(y,\pi(z_i))<(4p)^{-1}\}$ are pairwise disjoint with $|B_i|\simeq p^{-r}$, and the spherical Marcinkiewicz--Zygmund inequality \cite[Theorem~5.3.6(i)]{DaiXu2013} (for degree $2p$) yields
\begin{equation}\label{eq:spherical-sampling}
\sum_i|\widetilde q(\pi(z_i))|^s
\le\sum_i\sup_{B_i}|\widetilde q|^s
\lesssim p^r\norm{\widetilde q}_{L^s(S^r)}^s,\qquad s=1,2,
\end{equation}
which proves~\eqref{eq:shared-sampling}. Taking $T=\widehat K$, $r=d$, and $s=2$ in~\eqref{eq:shared-sampling}, and using $w_{\widehat K}\in L^{3/2}(\widehat K)$ (since $\lambda_j^{-3/4}$ is integrable on~$\widehat K$), H\"older's inequality with exponents $(3/2,3)$, and $H^1(\widehat K)\hookrightarrow L^6(\widehat K)$ for $d=2,3$, we obtain~\eqref{eq:compatible-sampling}:
\[
\sum_{x\in\mathcal X_p(\widehat K)}|q(x)|^2
\lesssim p^d\norm{w_{\widehat K}}_{L^{3/2}(\widehat K)}\norm{q}_{L^6(\widehat K)}^2
\lesssim p^d\norm{q}_{H^1(\widehat K)}^2.
\]

\emph{Step~3: Nodal inverse and energy estimates.}\enspace
On the reference $r$-simplex~$T$ ($r=1,2,3$), write $c:=(q(x))_{x\in\mathcal X_p(T)}$ and denote the target bound by $\norm{q}_{L^\infty(T)}\le R_{p,r}\enorm{c}$. For $r=1$, the GLL Lagrange basis $\{l_i\}_{i=0}^p$ on $[0,1]$ satisfies Fej\'er's inequality $\sum_{i=0}^p l_i(s)^2\le1$ \cite[Eq.~(46)]{Fejer1932}, so Cauchy--Schwarz gives $R_{p,1}=1$. For $r=2,3$, let $\{z_i\}=\mathcal X_p(T)\cap\operatorname{int}T$ and subtract the boundary extension $G:=E_{\partial T}q$. By Lemma~\ref{lem:compatible-faces} and~\eqref{eq:compatible-extension}, $\norm{G}_{L^\infty(T)}\lesssim\norm{q}_{L^\infty(\partial T)}\le R_{p,r-1}\enorm{c}$. Since $q-G\in B_p(T)$ expands in the interior bubble cardinal basis~\eqref{eq:bubble-cardinal} as $\sum_i(q(z_i)-G(z_i))\beta_{T,i}$, Cauchy--Schwarz over the $O(p^r)$ interior nodes gives
\begin{equation}\label{eq:nodal-decomposition}
\norm{q}_{L^\infty(T)}
\le\norm{G}_{L^\infty(T)}+\sum_i|q(z_i)-G(z_i)|
\lesssim\bigl(R_{p,r-1}+p^{r/2}\bigr)\enorm{c}+\sum_i|G(z_i)|.
\end{equation}

By the definition of~$G$, it suffices to bound $\sum_i|(E_Sq)(z_i)|$ for each $\varnothing\ne S\subsetneq I$. Applying~\eqref{eq:shared-sampling} with $s=1$ gives $\sum_i|(E_Sq)(z_i)|\lesssim p^r\int_T|E_Sq|w_T\,\mathrm dx$. If $|S|=1$ ($S=\{j\}$), then $(E_{\{j\}}q)(x)=\lambda_j(x)^pq(v_j)$, and direct beta integration over~$T$ yields $\int_T|E_{\{j\}}q|w_T\,\mathrm dx\lesssim p^{-r/2}|q(v_j)|\le p^{-r/2}\enorm{c}$. For $2\le|S|\le r$, choose $j\notin S$ with opposite facet~$H$ and write $x=ty+(1-t)v_j$ ($y\in H$, $0<t<1$). Then $\lambda_j(x)=1-t$ and $\lambda_k(x)=t\lambda_k(y)$ ($k\ne j$), which gives $(E_Sq)(x)=t^p(E_Sq)(y)$, $w_T(x)\lesssim t^{-r/2}(1-t)^{-1/2}w_H(y)$, and $\mathrm dx\simeq t^{r-1}\,\mathrm dt\,\mathrm dS(y)$. Since $t^{p+r/2-1}\le e^{-p(1-t)/2}$, we obtain
\begin{align*}
\int_T|E_Sq|w_T\,\mathrm dx
&\lesssim\Bigl(\int_0^1 t^{p+r/2-1}(1-t)^{-1/2}\,\mathrm dt\Bigr)\int_H|E_Sq|w_H\,\mathrm dS\\
&\lesssim p^{-1/2}\int_H|E_Sq|w_H\,\mathrm dS.
\end{align*}
Iterating $r+1-|S|$ times down to $F_S$ (where $E_Sq=q$) gives
\begin{equation}\label{eq:face-integral}
\int_T|E_Sq|w_T\,\mathrm dx
\lesssim p^{-(r+1-|S|)/2}\int_{F_S}|q|w_{F_S}\,\mathrm dS,\qquad 2\le|S|\le r.
\end{equation}

When $F_S$ is an edge ($|S|=2$), parametrize $F_S$ by $s\in[0,1]$ with GLL nodes $s_0,\ldots,s_p$ and endpoint cardinal functions $l_0,l_p$, so that $w_{F_S}(s)=2[s(1-s)]^{-1/2}$, and define the interior edge bubble $q_0(s):=q(s)-q(0)l_0(s)-q(1)l_p(s)$. For $p\ge2$, Cauchy--Schwarz and the Jacobi--Gauss quadrature bound \cite[Corollary~3]{JunghannsKaiser2023} applied to $q_0/[s(1-s)]\in\PP_{p-2}$ with weight $[s(1-s)]^{3/2}$ yield
\begin{align*}
\int_0^1\frac{|q_0|}{\sqrt{s(1-s)}}\,\mathrm ds
&\lesssim\Bigl(\int_0^1\frac{|q_0|^2}{\sqrt{s(1-s)}}\,\mathrm ds\Bigr)^{1/2}\\
&\lesssim p^{-1/2}\Bigl(\sum_{i=1}^{p-1}[s_i(1-s_i)]^2\Bigl|\frac{q_0(s_i)}{s_i(1-s_i)}\Bigr|^2\Bigr)^{1/2}
=p^{-1/2}\Bigl(\sum_{i=1}^{p-1}|q(s_i)|^2\Bigr)^{1/2},
\end{align*}
which holds trivially for $p=1$ ($q_0=0$). The endpoint remainder $q-q_0=q(0)l_0+q(1)l_p$ vanishes at the interior GLL nodes. Since $[s(1-s)]^{-1/2}\in L^{4/3}(0,1)$, H\"older's inequality, $l_0^2+l_p^2\le1$, and GLL quadrature norm equivalence with endpoint weights $O(p^{-2})$ \cite[pp.~57, 61]{KarniadakisSherwin2005} give
\begin{align*}
\int_0^1\frac{|q-q_0|}{\sqrt{s(1-s)}}\,\mathrm ds
&\lesssim\norm{q-q_0}_{L^4(0,1)}
\le\norm{q-q_0}_{L^\infty(0,1)}^{1/2}\norm{q-q_0}_{L^2(0,1)}^{1/2}\\
&\lesssim p^{-1/2}\bigl(|q(0)|^2+|q(1)|^2\bigr)^{1/2}.
\end{align*}
Combining the two estimates yields
\begin{equation}\label{eq:edge}
\int_{F_S}|q|w_{F_S}\,\mathrm dS
\lesssim p^{-1/2}\Bigl(\sum_{i=0}^p|q(s_i)|^2\Bigr)^{1/2}.
\end{equation}

For $r=2$, combining~\eqref{eq:shared-sampling} ($s=1$) with the vertex bound ($|S|=1$) and with~\eqref{eq:face-integral}--\eqref{eq:edge} ($|S|=2$) gives $\sum_i|G(z_i)|\lesssim p\enorm{c}$, so~\eqref{eq:nodal-decomposition} with $R_{p,1}=1$ yields $R_{p,2}\lesssim p$. For $r=3$, the vertex case $|S|=1$ gives $\int_T|E_Sq|w_T\,\mathrm dx\lesssim p^{-3/2}\enorm{c}$, while for $2\le|S|\le3$ ($w_{F_S}\in L^1(F_S)$), \eqref{eq:face-integral} implies $\int_T|E_Sq|w_T\,\mathrm dx\lesssim p^{-1/2}\norm{q}_{L^\infty(\partial T)}\le p^{-1/2}R_{p,2}\enorm{c}\lesssim p^{1/2}\enorm{c}$. Multiplying by $p^3$ in~\eqref{eq:shared-sampling} ($s=1$) gives $\sum_i|G(z_i)|\lesssim p^{7/2}\enorm{c}$, and~\eqref{eq:nodal-decomposition} yields $R_{p,3}\lesssim p^{7/2}$. Squaring $R_{p,d}$ ($R_{p,2}^2\lesssim p^2$ and $R_{p,3}^2\lesssim p^7$, matching $p^{d^2-2}$ for $d=2,3$) proves~\eqref{eq:compatible-inverse}, and Lemma~\ref{lem:polynomial-derivative} then yields~\eqref{eq:compatible-energy}:
\[
\norm{\nabla q}_{L^2(\widehat K)}^2+p^2\norm{q}_{L^\infty(\widehat K)}^2
\lesssim p^2(1+\log p)\norm{q}_{L^\infty(\widehat K)}^2
\lesssim p^{d^2}(1+\log p)\sum_{x\in\mathcal X_p}|q(x)|^2.
\]
\end{proof}

\section{Polynomial approximation on rectangular boxes}\label{app:box-approximation}

\begin{lemma}[Uniform box approximation]\label{lem:box-approximation}
Let $Q\subset\R^d$ be a rectangular box with side lengths $\ell_1,\ldots,\ell_d>0$ and $L:=\max_j\ell_j$. For any fixed integer $m\ge2$, every $v\in H^m(Q)$, and every integer $p\ge m-1$,
\[
\inf_{q\in\PP_p(Q)}\norm{\nabla(v-q)}_{L^2(Q)}
\le C_{m,d}\left(\frac{L}p\right)^{m-1}|v|_{H^m(Q)},
\]
where $\PP_p(Q)$ denotes total-degree polynomials and $C_{m,d}$ is independent of $p$ and $\ell_1,\ldots,\ell_d$.
\end{lemma}

\begin{proof}
By rigid-motion invariance of $\PP_p$ and of the $H^1$ and $H^m$ seminorms, we may assume after a translation and rotation that $Q=\prod_{k=1}^d J_k$, where each interval $J_k$ has length~$\ell_k$. Because plain $L^2$-orthogonal Legendre truncation is not uniformly bounded in the $H^1$ seminorm, we first build a tapered univariate operator that is simultaneously $L^2$- and $H^1$-seminorm stable. On $I=(-1,1)$, expand $f=\sum_{k\ge0}a_kL_k$ in Legendre polynomials normalized by $L_k(1)=1$ ($\norm{L_k}_{L^2(I)}^2=2/(2k+1)$). For $n\ge1$, define $S_nf:=\sum_{k\ge0}\lambda_ka_kL_k$ with $\lambda_k=1$ for $0\le k\le n$, $\lambda_k=2-k/n$ for $n<k<2n$, and $\lambda_k=0$ for $k\ge2n$. Then $S_n$ maps into $\PP_{2n}(I)$, reproduces $\PP_n(I)$, and is an $L^2$ contraction. Writing $f'=\sum_{j\ge0}b_jL_j$ and $(S_nf)'=\sum_{j\ge0}\widetilde b_jL_j$ for polynomial~$f$, Legendre differentiation identities give
\[
\widetilde b_j=\lambda_{j+1}b_j+(2j+1)\sum_{\substack{k\ge j+2\\ k-j\ \mathrm{even}}}\frac{\lambda_{k+1}-\lambda_{k-1}}{2k+1}b_k.
\]
Since $|\lambda_{k+1}-\lambda_{k-1}|\le2/n$ and vanishes outside $n\le k\le2n$, the off-diagonal operator in $L^2$-normalized coordinates $b_j/\sqrt{2j+1}$ has squared Hilbert--Schmidt norm bounded by
\[
\sum_{k=n}^{2n}\sum_{0\le j\le k-2}\frac{2j+1}{2k+1}|\lambda_{k+1}-\lambda_{k-1}|^2
\lesssim n^{-2}\sum_{k=n}^{2n}k\lesssim1,
\]
which gives $\norm{(S_nf)'}_{L^2(I)}\lesssim\norm{f'}_{L^2(I)}$ on $H^1(I)$ by density.

Truncating the Legendre series and using the weighted orthogonality identity
\[
\int_{-1}^1(1-x^2)^r|f^{(r)}(x)|^2\,\mathrm dx
=\sum_{k\ge r}\frac{2}{2k+1}\frac{(k+r)!}{(k-r)!}|a_k|^2
\]
gives $\inf_{q\in\PP_j(I)}\norm{f-q}_{L^2(I)}\le C_r(j+1)^{-r}\norm{f^{(r)}}_{L^2(I)}$ for $j\ge r-1\ge0$. Since $S_n$ reproduces $\PP_n(I)$ and is an $L^2$ contraction, $\norm{(\operatorname{Id}-S_n)f}_{L^2(I)}\le2\inf_{q\in\PP_n(I)}\norm{f-q}_{L^2(I)}$. For the derivative error ($n\ge m-1$), choose $p_{n-1}\in\PP_{n-1}(I)$ satisfying $\norm{f'-p_{n-1}}_{L^2(I)}\le C_mn^{-(m-1)}\norm{f^{(m)}}_{L^2(I)}$ and let $q\in\PP_n(I)$ be an antiderivative of $p_{n-1}$. Then $[(\operatorname{Id}-S_n)f]'=[(\operatorname{Id}-S_n)(f-q)]'$, so $H^1$-seminorm stability yields
\[
\norm{[(\operatorname{Id}-S_n)f]'}_{L^2(I)}\lesssim\norm{f'-p_{n-1}}_{L^2(I)}\lesssim n^{-(m-1)}\norm{f^{(m)}}_{L^2(I)}.
\]
Affine rescaling from~$I$ to any interval~$J$ of length~$\ell$ preserves both stability constants and yields, for $n\ge m-1$,
\begin{align*}
\norm{(\operatorname{Id}-S_n)f}_{L^2(J)}&\le C_m(\ell/n)^{m-1}\norm{f^{(m-1)}}_{L^2(J)},\\
\norm{[(\operatorname{Id}-S_n)f]'}_{L^2(J)}&\le C_m(\ell/n)^{m-1}\norm{f^{(m)}}_{L^2(J)}.
\end{align*}

For $p\ge2d(m-1)$, set $n=\lfloor p/(2d)\rfloor$ and let $S_{n,k}$ act along coordinate~$k$ of~$Q$. Then $q:=S_{n,1}\cdots S_{n,d}v$ has degree at most $2n$ in each variable, hence total degree at most $2dn\le p$. Expanding the telescoping sum
\[
\operatorname{Id}-S_{n,1}\cdots S_{n,d}
=\sum_{k=1}^d S_{n,1}\cdots S_{n,k-1}(\operatorname{Id}-S_{n,k})
\]
and applying the univariate bounds by Fubini's theorem gives, for $1\le j\le d$,
\[
\norm{\partial_j(v-q)}_{L^2(Q)}
\le C_{m,d}n^{-(m-1)}\sum_{k=1}^d\ell_k^{m-1}\norm{\partial_k^{m-1}\partial_jv}_{L^2(Q)}
\lesssim\left(\frac{L}p\right)^{m-1}|v|_{H^m(Q)}.
\]
Here $k=j$ uses the derivative bound on $\operatorname{Id}-S_{n,j}$, whereas $k\ne j$ applies the $L^2$ bound to $(\operatorname{Id}-S_{n,k})\partial_jv$ and uses $H^1$-seminorm stability of $S_{n,j}$ when $j<k$. For the remaining low-degree range $m-1\le p<2d(m-1)$, the convex-domain Bramble--Hilbert lemma \cite[Theorem~1.1]{DekelLeviatan2004} yields $q\in\PP_{m-1}(Q)\subset\PP_p(Q)$ such that
\[
\norm{\nabla(v-q)}_{L^2(Q)}\le C_{m,d}L^{m-1}|v|_{H^m(Q)}.
\]
Absorbing the bounded factor $p^{m-1}<[2d(m-1)]^{m-1}$ into $C_{m,d}$ completes the proof.
\end{proof}

\begin{remark}[Comparison with classical $hp$-estimates]\label{rem:box-approximation-comparison}
Embedding $\mathbb Q_{\lfloor p/d\rfloor}\subset\PP_p$ via classical tensor-product bounds \cite[Lemma~4.67]{Schwab1998} yields optimal order only for $m\le\lfloor p/d\rfloor+1$, whereas Lemma~\ref{lem:box-approximation} covers the full range $m\le p+1$ independently of the box aspect ratio.
\end{remark}

\bibliographystyle{plain}
\bibliography{references}

\end{document}